\documentclass[a4paper,11pt]{article}
\usepackage[T1]{fontenc}
\usepackage{lmodern}
\usepackage{jheppub}
\usepackage{amsthm,mathrsfs}
\usepackage[expansion=false]{microtype}
\newtheorem{theorem}{Theorem}[section]
\newtheorem{maintheorem}{Theorem}

\newtheorem{proposition}[theorem]{Proposition}
\newtheorem{lemma}[theorem]{Lemma}
\newtheorem{corollary}[theorem]{Corollary}
\theoremstyle{definition}
\newtheorem{definition}[theorem]{Definition}
\theoremstyle{remark}
\newtheorem{remark}[theorem]{Remark}
\newcommand{\R}{\mathbb R}
\newcommand{\C}{\mathbb C}
\newcommand{\vol}{\operatorname{vol}}
\newcommand{\Spin}{\operatorname{Spin}}
\newcommand{\cl}{\operatorname{cl}}
\newcommand{\eps}{\varepsilon}
\newcommand{\ad}{\operatorname{ad}}

\hypersetup{pdftitle={A finite Penrose-Ward transform for the Kapustin-Witten equations and boundary data at Nahm poles},pdfauthor={Guangzhen Ren},bookmarksnumbered=true}
\title{A finite Penrose--Ward transform\\
for the Kapustin--Witten equations\\
and boundary data at Nahm poles}
\author{Guangzhen Ren}
\affiliation{Department of Mathematics, \\
Zhejiang International Studies University, Hangzhou, China}
\emailAdd{gzren@zisu.edu.cn}

\abstract{We construct a finite Penrose--Ward transform for the
Kapustin--Witten equations on flat space. For every regular parameter,
a quartic cup product recovers all seven equations. With a normalized
spin boost, Ward bundles and their isomorphisms are determined by
their fourth-order truncations in the odd coordinates. Without this
grading, the obstruction at sixth order in the odd coordinates
imposes a second-order equation on an adjoint scalar. For a simple
gauge group $G$ with Coxeter number $h_G$, arbitrary free analytic
data at a fixed principal Nahm pole on a flat boundary yield
convergent Laurent solutions. The normal jet of order $h_G+1$
determines the scaled fields, and this order is sharp. Setting the
normal Higgs component $\phi_r$ to zero reduces the number of free
functions per generator from three to two. For the compact real
form and real parameters, we prove sharp uniqueness for smooth
solutions with bounded remainders on a flat three-torus. At the
model, the closed span in $L^2$ of the linearized slice data for
$\phi_r=0$ and the infinitesimal compact gauge directions is
Lagrangian. A Laurent coefficient yields a necessary Chern--Simons
period condition for a flat end. We exhibit two solutions with the
same conserved value. The complex connection approaches a flat
limit in one and develops unbounded curvature at finite radius
in the other.}
\begin{document}
\maketitle
\flushbottom

\section{Introduction}\label{sec:KW}

The Kapustin--Witten (KW) equations arise from the geometric
Langlands twist of four-dimensional $\mathcal N=4$ super
Yang--Mills theory \cite[\S3.2]{KW}. On a three-manifold times
an interval they describe the evolution of a complex connection.
In analytically continued Chern--Simons theory \cite{WittenCS}
and Teichm\"uller topological field theory \cite{Mikhaylov2018},
one would like to know which modes at a Nahm pole occur in actual
solutions and which constrain the other end.

We determine the independent analytic data at a fixed principal
pole on a flat boundary. For $SU(2)$ in a fixed temporal frame,
nine functions are free. Requiring the normal Higgs field to vanish
leaves six. On a three-torus the mean of one of these six constrains
the existence of a flat end.

Our Penrose--Ward transform starts in eight dimensions. A classical
null two-plane test \cite{Ward1977,AtiyahWard1977,AHS1978} cannot
detect $\Spin(7)$ instantons directly, since every nonzero bivector
annihilating their curvatures has rank four or eight
(Proposition~\ref{prop:no-planes}). We use two odd directions.
Quadratic coordinate shifts differentiate the connection coefficients,
and matrix multiplication supplies their commutator. The resulting
quartic cup product detects the field equations and, at a pole,
computes the freedom in each successive normal extension
(Proposition~\ref{prop:normal-cohomology}).

\subsection{Fields and incidence space}
Work locally on a polydisc $V\subset\C_x^4$ with the complex-bilinear
Euclidean metric and orientation $1234$. Use the complex-linear
Hodge star. For a holomorphic $GL_n(\C)$ connection $A$ and an
adjoint-valued one-form $\phi$, put
\begin{equation}\label{eq:XY}
 X=F_A-B_\phi,\qquad Y=d_A\phi,\qquad
 \mathsf m=d_A^*\phi=-*d_A*\phi.
\end{equation}
Here $F_A=dA+\tfrac12[A\wedge A]$ and
$B_\phi=\tfrac12[\phi\wedge\phi]$, so $(B_\phi)_{ij}=[\phi_i,\phi_j]$.
At $[u:v]\in\mathbb P^1$ the KW equations are
\begin{equation}\label{eq:KW}
 (uX+vY)^+=0,\qquad (vX-uY)^-=0,\qquad \mathsf m=0 .
\end{equation}
For $t=v/u\ne0,\infty$ the projections are $(X+tY)^+=(X-t^{-1}Y)^-=0$
\cite[\S3.2, (3.29)]{KW}. The third equation is the moment condition
for the compact gauge group \cite[\S5]{GU}. Equivalently the first two
equations read $(u-iv)F_{A+i\phi}+(u+iv)*F_{A-i\phi}=0$, since the
left side is $2(uX+vY)^+-2i(vX-uY)^-$. At $t=1$ they give $X+*Y=0$.

Call $[u:v]$ \emph{regular} if $u^2+v^2\ne0$. The groupoid
$\mathsf{KW}_{\C,[u:v]}(V;GL_n)$ has holomorphic solutions on rank-$n$
bundles as objects and gauge isomorphisms as arrows. Our active
convention is $A\mapsto gAg^{-1}-(dg)g^{-1}$, $\phi\mapsto g\phi g^{-1}$.
For real parameters we also consider skew-Hermitian fields in
unitary frames on the real slice.

Let $S$ and $W$ be the positive half-spin and vector representations
in ten dimensions, with bracket $B:\operatorname{Sym}^2 S\to W$.
The incidence fibre is the spinor tenfold
\[
 \mathcal P=\{[\zeta]\in\mathbb P(S):B(\zeta,\zeta)=0\}
 \simeq\operatorname{OGr}^+(5,10).
\]
In the Fock model for $E_8=\C_x^4\oplus\C_y^4$ take
$q=(v+iu)1+(v-iu)\vol\in S_8^+\subset S$.
On $\mathscr M=V^{4|16}$ use the odd operators of \eqref{eq:flat-DQ}.
The quotient
\[
 \mathscr Y_{[u:v]}(V)=(\mathscr M\times\mathcal P)/
          \langle\zeta^aD_a,q^aQ_a\rangle
\]
has dimension $14|14$ and reduction $V\times\mathcal P$ at every
regular parameter. Using all eight even coordinates gives
$\mathscr Y_q^{(8)}$ of dimension $18|14$. A graded Ward bundle
is a rank-$n|0$ holomorphic bundle trivial on every reduced incidence
fibre, with a spin boost linearization acting trivially on the space
of sections of each such fibre (Definition~\ref{def:graded-Ward}).
We use ordinary coefficients. Germs retain the complete fibre.

\begin{maintheorem}[Penrose--Ward correspondence]\label{thm:intro-correspondence}
Fix a regular $[u:v]$. Let $X_8$ be a flat complex affine eight-manifold
whose linear chart changes have compatible lifts to $\Spin(7,\C)_q$.
Then $\mathsf W^{(8)}_q(X_8)$ is naturally equivalent to
the groupoid of rank-$n$ holomorphic bundles with holomorphic connection
satisfying $\cl(F_\nabla)q=0$. On $V\times\C_y^4$ equivariant
reduction by translations in $y$ gives
\begin{equation}\label{eq:main-complex}
 \mathsf W_{[u:v]}(V)\simeq\mathsf{KW}_{\C,[u:v]}(V;GL_n).
\end{equation}
For real parameters and real flat backgrounds with compatible real
lifts, positive compact-real Ward germs correspond to real analytic
unitary solutions. Fixing and preserving a real unit trivialization
of the determinant Ward line gives the $SU(n)$ version.
\end{maintheorem}

\subsection{Two finite restrictions}
Write $\mathsf W_{\le k}$ for truncation of transitions and arrows
through odd degree $k$. The odd conormal has fibres
$K_{[\zeta]}=\operatorname{Ann}_{S^*}\langle\zeta,q\rangle$.
Let $c^\alpha$ be the class of the differences in
\eqref{eq:alpha-quadratic-primitive}. A subscript $0$ denotes boost invariants.

\begin{maintheorem}[Quartic obstruction]\label{thm:finite-intro}
At a regular parameter, $\alpha\mapsto c^\alpha$ identifies $E_8^*$
with $H^1(\mathcal P,\Lambda^2 K)_0$. Cup product
$\mu_q(\alpha\wedge\beta)=c^\alpha\smile c^\beta$ gives an exact sequence
\[
 0\longrightarrow\mathfrak{spin}(7,\C)_q
 \longrightarrow\Lambda^2 E_8^*
 \xrightarrow{\ \mu_q\ }H^2(\mathcal P,\Lambda^4 K)
 \longrightarrow0 .
\]
In a reduced frame the obstruction to lifting $\sum_M U_M c^M$
to degree four is $\mu_q(\mathcal F)$ for the curvature of
$\sum_M U_M\,dw^M$, with internal derivatives zero after reduction.
For graded Ward bundles in both dimensions, including positive real
data, restriction to degree two is fully faithful and restriction to
degree four is an equivalence of groupoids.
\end{maintheorem}

Without the boost action, a fourth-degree lift in four dimensions
leaves an adjoint field $\Psi$ unconstrained. The sole further
obstruction is $\sum_\mu(D_\mu^2+\operatorname{ad}_{\phi_\mu}^2)\Psi$
up to normalization. It occurs in degree six, which is sharp
(Proposition~\ref{prop:sextic}).

Let $D=\{r=0\}$ be a flat hyperplane with non-isotropic conormal.
Normalize $g^{-1}(dr,dr)=1$ and take local lifts $r_i$ of $r$.
For the nilradical $I$ of the even sheaf, the rings $\mathcal O^e[I/r_i]$
glue to $\mathcal A_D$ with nilradical $N$ and divisor ideal
$\mathfrak d=(r_i)$. The quadratic data record $W=rU$.
Fix a principal residue $R$ from \eqref{eq:model-pair} and the
boundary type $\mathcal H_R$ of Section~\ref{sec:model-criterion}
without a boundary framing.

\begin{maintheorem}[Principal poles]\label{thm:principal-intro}
Let $G$ be a connected complex simple linear algebraic group with
Coxeter number $h_G$. Fix a regular parameter and a flat hyperplane
$D$ with non-isotropic conormal. In either eight or four dimensions,
restriction of graded Ward $G$-bundle germs of type $\mathcal H_R$
induces an equivalence
\[
 \mathsf W_D(R)\xrightarrow{\ \sim\ }\mathsf W_{D,h_G+1,\le4}(R)
\]
from $\mathcal A_D$ to $\mathcal A_D/(N^3+\mathfrak d^{\,h_G+2})$.
The normal order $h_G+1$ in $W$ is optimal. In temporal gauge with
fixed residue, $3\dim_\C\mathfrak g$ arbitrary holomorphic boundary
functions parametrize Laurent germs with holomorphic remainder.
Residual gauges are constant central elements. For real parameters
and a real hyperplane with real unit normal, the result restricts
to compact forms and real analytic data.
\end{maintheorem}

The two indices record normal order in $W$ and odd degree.
There are seven tangential variables before reduction and three
afterwards. Reduction requires a divisor pulled back from the base. For $SL_n$
the last free term occurs at $r^n$ in the unscaled fields.
Proposition~\ref{prop:smooth} gives the corresponding sharp
uniqueness result for smooth periodic solutions with bounded
remainders in the compact real setting.

\subsection{From the pole to a three-dimensional slice}
In temporal gauge, imposing $\phi_r=0$ gives Chern--Simons flow for
$z=A_Y+i\phi_Y$ subject to the moment condition.

\begin{maintheorem}[Boundary data for Chern--Simons flow]\label{thm:flow-intro}
In the four-dimensional setting of Theorem~\ref{thm:principal-intro},
the condition $\phi_r=0$ leaves $2\dim_\C\mathfrak g$ arbitrary
holomorphic functions and preserves the optimal scaled order $h_G+1$.
The constraint on the remaining coefficients is
\eqref{eq:normal-condition}.

On a flat three-torus $Y$, fix the compact form, real parameter,
branch and model frame. Evaluation on a common slice pulls the
symplectic form on complex connections back to zero for every
finite-dimensional real analytic family of periodic solutions with
$\phi_r=0$. At the model take the normalized linearized solutions with
$\phi_r=0$ that extend to this slice. The $L^2$ closure of their
traces plus infinitesimal compact gauge directions is Lagrangian.

For the full system, a scalar $c$ in the free coefficient at order
$r^2$ of the unscaled remainder determines a conserved quantity,
\[
 \operatorname{Im}\bigl(\bar\lambda\operatorname{CS}(z)\bigr)
     =-3\int_Y c\,\operatorname{vol}_Y,\qquad
 \lambda=-(u+iv)/(u-iv),
\]
with the normalization of Section~\ref{sec:phase}. Subsequential $C^1$
convergence to a flat connection modulo complex gauge at infinity
requires \eqref{eq:period-test}.
\end{maintheorem}

Propositions~\ref{prop:singlet} and~\ref{prop:paired} compute a
blow-up radius and show that the period test is insufficient even
when $c$ vanishes identically.

\subsection{Relation to earlier work}
The construction builds on ten-dimensional superspace
\cite{Witten10,HS,HHS,Howe1991}. Movshev--Schwarz \cite[\S3]{MS}
divide by $\zeta^aD_a$. We also divide by $q^aQ_a$, retain complete
reduced fibres and normalize the boost. For supercharges and
derived twists see \cite[\S11.3.5, or \S10.3.5 in the preprint]{Taxonomy}
and \cite{EagerHahnerSaberiWilliams,ESW,ElliottYoo18,ElliottYoo25}.
Formal neighbourhoods enter ambitwistor descriptions of Yang--Mills
theory \cite{Witten1978,IYG1978,MasonSkinner}, and even nilpotent
coordinates describe a self-dual subsector \cite[\S3.3]{Saemann}.
Here a comparison of resolutions on the spinor tenfold determines
the product and the exact truncation degree.

Harland--Popov \cite[(3.18)--(3.20)]{HarlandPopov2012} obtain the
two duality projections and the moment equation by reduction.
See also \cite[Proposition~2.1]{DunajskiHoegner} at $t=0$ and
\cite[\S4.2]{DKP} at $t=\infty$. We lift the reduction to bundles
on a translation torsor with no section even through odd degree two.

Henningson \cite[(1.7)--(1.10), (3.51)]{Henningson} sets aside the
conserved moment constraint in the tangential flow. For the
hyperbolic $\mathfrak{so}(3)$ problem, Mikhaylov
\cite[\S3.2, (4.10)--(4.12), (A.15) and text after (A.19)]{Mikhaylov2018}
counts six functions and three gauge directions and identifies the
mode controlling $\phi_r$. In our orthogonal projections the
condition $\phi_r=0$ involves a tangential derivative of a lower
coefficient. We derive it for all simple groups and all three
branches \cite[\S5.1.1]{Mikhaylov2018}.

For ordinary poles, Mazzeo--Witten \cite[Proposition~5.9]{MazzeoWittenNahm}
proved polyhomogeneity. He \cite[Theorems~1.1--1.2 and Proposition~3.6]{HeExpansion}
proved finite determination of the formal expansion in temporal
gauge and absence of logarithms for Einstein boundary metrics.
For the Haydys--Witten equations, Bleher computes free terms
through order two for generic twist and $F_\omega=0$
\cite[Lemma~4.1]{BleherDecoupled} and the $SU(n)$ indicial roots
in a fixed gauge \cite[Proposition~7.4]{BleherTwisted}.
We prove compatibility at every resonance and convergence for
arbitrary free analytic data on flat patches. Related global results
concern gluing \cite{HeGluing}, Higgs bundles and opers
\cite{HeMazzeoEB1,HeMazzeoEB2,HeMazzeoOpers} and Hecke modifications
\cite{HeWalpuskiHecke}.

Sections~\ref{sec:CliffordPW}--\ref{sec:eight-new} prove
Theorems~\ref{thm:intro-correspondence} and~\ref{thm:finite-intro}.
Sections~\ref{sec:boundary-ring}--\ref{sec:flow} prove
Theorems~\ref{thm:principal-intro} and~\ref{thm:flow-intro}.
Section~\ref{sec:scope} constructs transitions and nonabelian examples.

\section{The scalar-spinor reduction}
\label{sec:CliffordPW}

On $E_8=\C_x^4\oplus\C_y^4$ use the complexified Euclidean metric
and orientation $dx^{1234}\wedge dy^{1234}$. Put
$dz^j=dx^j+i\,dy^j$, $d\bar z^j=dx^j-i\,dy^j$. In the Fock model
$S_8^+=\Lambda^{\rm even}(\C^4)^*$ use exterior multiplication
$w_j=e^j\wedge(\cdot)$ and contraction $\iota_j$, with
\[
 \cl(dx^j)=w_j-\iota_j,\qquad
 \cl(dy^j)=i(w_j+\iota_j),\qquad \vol=e^{1234}.
\]
Thus $\cl(\alpha)^2=-g^{-1}(\alpha,\alpha)$ and
$\cl(F)=\tfrac12\sum F_{IJ}\cl(e^I)\cl(e^J)$ in an orthonormal
coframe. Set
\begin{equation}\label{eq:Clifford-pencil}
 a=v+iu,\qquad b=v-iu,\qquad
 q_{u,v}=a\,1+b\,\mathrm{vol}.
\end{equation}

The curvature of the translation-invariant connection
$\mathcal A=\sum_i(A_i dx^i+\phi_i dy^i)$ satisfies
\[
 \mathcal F_{\bar i\bar j}=\tfrac14(X+iY)_{ij},\qquad
 \mathcal F_{ij}=\tfrac14(X-iY)_{ij},\qquad
 \sum_i\mathcal F_{i\bar i}=-\tfrac i2\mathsf m .
\]
On the labels $1,\ldots,4$ let $*_4$ use orientation $1234$. Then
\begin{equation}\label{eq:Clifford-KW-identity}
 \cl(\mathcal F)q_{u,v}
 =i\mathsf m(a\,1-b\,\vol)
 +\sum_{i<j}\left\{a(X+iY)-b*_4(X-iY)\right\}_{ij}e^{ij}.
\end{equation}
Indeed $\cl(dz^i)=-2\iota_i$, $\cl(d\bar z^i)=2w_i$ and
$\iota_i\iota_j\vol=-\frac12\epsilon_{ijkl}e^{kl}$.
The mixed $(1,1)$ part acts on $1,\vol$ by minus and plus twice
its trace, respectively.

\begin{proposition}\label{prop:Clifford-KW}
For every $[u:v]\in\mathbb P^1$, the equation
$\cl(\mathcal F)q_{u,v}=0$ is equivalent to \eqref{eq:KW}.
\end{proposition}
\begin{proof}
The singlets in \eqref{eq:Clifford-KW-identity} give $\mathsf m=0$
since $a,b$ cannot both vanish. The self-dual and anti-self-dual
parts of the two-form coefficient are respectively $2i(uX+vY)^+$
and $2(vX-uY)^-$. This uses no division by a parameter.
\end{proof}

The spinor norm is a nonzero multiple of $ab=u^2+v^2$.
At a regular parameter triality identifies the stabilizer of $q$
in $\Spin(8,\C)$ with $\Spin(7,\C)$. Its Lie algebra is the
twenty-one-dimensional curvature annihilator in $\Lambda^2 E_8^*$.

\begin{lemma}\label{lem:Dirac-onshell}
At a regular parameter, $\cl(\mathcal F)q=0$ implies the
eight-dimensional Yang--Mills equation.
\end{lemma}
\begin{proof}
For the invariant complex-bilinear spin pairings,
$\langle\cl(v)q,\cl(w)q\rangle_-=
\epsilon\,g(v,w)\langle q,q\rangle_+$ with a nonzero convention
constant $\epsilon$. The bivector part drops out by skew-adjointness.
Thus $v\mapsto\cl(v)q$ is an isomorphism.
Apply $\cl(e^k)D_k$ to $\cl(\mathcal F)q=0$. Since $q$ is constant,
the alternating triple term vanishes by Bianchi, leaving
$(D^m\mathcal F_{mn})\cl(e^n)q=0$. The isomorphism gives the claim.
\end{proof}

\begin{remark}\label{sec:exceptional}
At $t=i$ the equations are $F_{A+i\phi}=0$ and $\mathsf m=0$.
The abelian pair $\phi=(x^1)^2dx^2$, $A=-i\phi$ solves them, but
$d^*d\phi=-2dx^2$, so the eight-dimensional Yang--Mills equation
fails. Take $A=i\phi$ for $t=-i$. At either parameter $q$ is pure.
At $[\zeta]=[q]$ the two reduced odd directions are proportional,
so their span fails the constant-rank condition used below.
\end{remark}

\section{The pure-spinor quotient and graded bundles}\label{sec:ward-core}
\subsection{Two odd directions}
Let $W$ be the complexification of
$\R_x^4\oplus\R_y^4\oplus\R^{1,1}$ with metric $\eta$, and $S$
the complexified positive Majorana--Weyl module of $\Spin(9,1)$.
Write $E_x=\C_x^4$, $E_y=\C_y^4$, and $B_X$ for the projection
of $B$ to $E_x$. Use left odd derivatives on $\mathscr M=V^{4|16}$.
With $\mu$ running over the four physical coordinates, put
\begin{equation}\label{eq:flat-DQ}
 D_a=\partial_{\theta^a}+B^\mu_{ab}\theta^b\partial_\mu,\qquad
 Q_a=\partial_{\theta^a}-B^\mu_{ab}\theta^b\partial_\mu.
\end{equation}
The anticommutators satisfy
$\{D_a,D_b\}=-\{Q_a,Q_b\}=2B^\mu_{ab}\partial_\mu$ and
$\{D_a,Q_b\}=0$. The complex spin boost acts with weights
\begin{equation}\label{eq:boost-grading}
 W=(E_8)_0\oplus(\C e_+)_{2}\oplus(\C e_-)_{-2},\qquad
 S=(S_8^+)_{1}\oplus(S_8^-)_{-1},
\end{equation}
where $e_\pm=(e_9\mp e_0)/\sqrt2$ and $\eta(e_+,e_-)=1$.
Appendix~\ref{app:spin-conventions} gives
\begin{equation}\label{eq:q-square}
 B(q,q)=\sqrt2\,(u^2+v^2)e_+ .
\end{equation}
Thus $q$ is non-pure at every regular parameter, while its square
projects to zero on $E_8$. We assume regularity henceforth.

The quadrics $Q_\alpha=\alpha B(\zeta,\zeta)$, $\alpha\in W^*$,
vanish on the closed spinor orbit since twice the highest weight of $S$
is not a weight of $W$. They span the degree-two ideal by
irreducibility of $W^*$, \eqref{eq:q-square} and the ten generators
in the resolution of \cite[Corollary~4.6 in the preprint]{KuznetsovSpinor}
(see Lemma~\ref{lem:syzygies}). The same resolution gives
\begin{equation}\label{eq:pure-cohomology}
 H^0(\mathcal P,\mathcal O)=\C,\qquad
 H^0(\mathcal P,\mathcal O(1))=S^*,\qquad
 H^j(\mathcal P,\mathcal O)=0\quad(j>0)
\end{equation}
so pure spinors span $S$.

On $\mathscr F=\mathscr M\times\mathcal P$, the operator
$d_\zeta=\zeta^aD_a$ raises homogeneity in $\zeta$ by one.
Purity and \eqref{eq:q-square} give $d_\zeta^2=Q_q^2=0$ for
$Q_q=q^aQ_a$. The two operators anticommute and span an intrinsic
$0|2$ distribution since $[\zeta]\ne[q]$. Their common kernel is
independent of scale. The boost \eqref{eq:boost-grading} acts on
$\theta$ and projectively on $[\zeta]$, fixing $x$ and preserving
the distribution since it preserves $\C q$.

\subsection{Quotient charts}\label{sec:charts}
Choose a boost eigenbasis of $S$ beginning with $q$, real when
$q$ is real. Let $\ell$ be the first dual covector and write
\[
 s=\ell(\theta),\qquad \omega=\theta-qs,\qquad
 \zeta'=\zeta-q\ell(\zeta),\qquad
 \widetilde x=x+sB_X(q,\theta).
\]
Since $Q_q s=1$ and $Q_q$ kills $\omega,\widetilde x$, these last
two coordinates and $[\zeta]$ describe the first step, division by
$Q_q$.
For $\alpha\in\operatorname{Ann}_{W^*}B(q,q)$ put
\begin{equation}\label{eq:universal-b}
 b^\alpha=\alpha B(\zeta+q\ell(\zeta),\omega).
\end{equation}
Superscripts $x^\mu,y^\mu$ denote coordinate covectors and $b^x$
collects the four $b^{x^\mu}$. On $Q_q$-invariants the remaining
derivative is
\begin{equation}\label{eq:finite-odd-d}
 d=\delta_0+\delta_1,\qquad
 \delta_0=\iota_{\zeta'},\qquad
 \delta_1=\sum_\mu b^{x^\mu}\partial_{\widetilde x^\mu}.
\end{equation}
Indeed $d_\zeta\widetilde x=B_X(\zeta,\theta)+\ell(\zeta)B_X(q,\theta)
-sB_X(q,\zeta)=b^x$. Also $\delta_0 b^\alpha=Q_\alpha$
as polynomials, hence zero on the pure cone.

Index the other basis vectors by $1\le i\le15$. The invariant
principal opens $\mathcal U_i=\{\zeta^i\ne0\}$ cover $\mathcal P$
and have Stein finite intersections. On $\mathcal U_i$ put
\begin{equation}\label{eq:quotient-even-coordinates}
 \eps_i=\omega^i/\zeta^i,\qquad
 \xi_i=\omega-\zeta'\eps_i,\qquad
 \widehat x_i=\widetilde x-\eps_i b^x .
\end{equation}
For a local representative of $\zeta$ we have $d\eps_i=1$,
$d\xi_i=d\widehat x_i=0$. The inverse change is $\omega=\xi_i+\zeta'\eps_i$,
$\widetilde x=\widehat x_i+\eps_i b^x(\zeta,\xi_i)$, since
$\delta_0 b^x=0$ on the cone. Thus the common invariants have
coordinates $[\zeta],\widehat x_i$ and the fourteen independent
components of $\xi_i$. They are independent of the representative.
This gives the double fibration
\[
 \mathscr M\xleftarrow{\ p\ }\mathscr F
 \xrightarrow{\ \pi_q\ }\mathscr Y_{[u:v]}(V)
\]
with quotient of dimension $14|14$ and reduction $V\times\mathcal P$.
On overlaps
\begin{equation}\label{eq:even-overlap}
 \xi_j=\xi_i-\zeta'(\eps_j-\eps_i),\qquad
 \widehat x_j-\widehat x_i=(\eps_i-\eps_j)b^x,\qquad
 \eps_j-\eps_i=\xi_i^j/\zeta^j .
\end{equation}
For the ideal $\mathcal J_Y$ generated by odd sections this gives
$\mathcal J_Y/\mathcal J_Y^2=\operatorname{pr}_{\mathcal P}^*K$,
where
\begin{equation}\label{eq:odd-conormal}
 0\to K\to S^*\otimes\mathcal O_{\mathcal P}
 \xrightarrow{\lambda\mapsto(\lambda(\zeta),\lambda|_{\C q})}
 \mathcal O_{\mathcal P}(1)\oplus
 ((\C q)^*\otimes\mathcal O_{\mathcal P})\to0 .
\end{equation}
The second target line has boost weight $-1$.

\subsection{Evaluation}
\begin{proposition}\label{prop:reduced-fibre-criterion}
A rank-$n|0$ bundle $\mathcal F$ on $\mathscr F$ is trivial on
every ordinary fibre $\{x\}\times\mathcal P$ if and only if
$p_*\mathcal F$ is locally free of rank $n|0$ and evaluation
$p^*p_*\mathcal F\to\mathcal F$ is an isomorphism. In this case
$R^jp_*\mathcal F=0$ for $j>0$.
\end{proposition}
\begin{proof}
For the forward implication apply \eqref{eq:pure-cohomology}
and Grauert's theorem \cite[\S7, Satz~5]{Grauert1960} on the
reduction to obtain $\mathcal F_0\simeq p_0^*E_0$, with
$p_0:V\times\mathcal P\to V$ and $E_0=p_{0*}\mathcal F_0$.
Lift a local evaluation frame through successive powers of
$\mathcal J=(\theta)$. At step $k$ the kernel is the pullback of
$(\mathcal J^k/\mathcal J^{k+1})\otimes E_0$ and has no higher
direct images. The lifted sections form a frame by nilpotent
Nakayama and frame the direct image as well, since functions
on the product are constant along the compact fibre. The induction
ends at $k=16$. The resulting pullback description gives the
vanishing and also proves the converse.
\end{proof}

\begin{definition}\label{def:graded-Ward}
An object of the graded Ward groupoid $\mathsf W_{[u:v]}(V)$ is a rank-$n|0$ holomorphic
bundle $\mathcal V$ on $\mathscr Y_{[u:v]}(V)$ with holomorphically
trivial restrictions to the complete reduced incidence fibres
and a holomorphic boost linearization acting trivially on
$E_0=p_{0*}\mathcal V_{\rm red}$. Arrows are equivariant
isomorphisms. Omitting the linearization gives $\mathsf W^{\rm un}$.
\end{definition}

By Proposition~\ref{prop:reduced-fibre-criterion},
$\pi_q^*\mathcal V\simeq p^*E$ with $E=p_*\pi_q^*\mathcal V$
and $E_{\rm red}=E_0$. Over ordinary coefficients, all transition
and arrow matrices are even. We may therefore work on the ringed
space with sheaf $\mathcal O^e=\mathcal O_{\mathscr Y,\rm ev}$.

\section{Conormal cohomology and the curvature obstruction}
\label{sec:quotient-construction}
\subsection{Restriction to the line through \texorpdfstring{$q$}{q}}
Let $P=\operatorname{Sym}S^*$ and
$R=\bigoplus_{j\ge0}H^0(\mathcal P,\mathcal O(j))$.
For the action on functions use $g\cdot f=f\circ g^{-1}$.
Write $\C_w$ for the line of boost weight $w$.

\begin{lemma}\label{lem:syzygies}
The equivariant free resolution $F_\bullet$ of $R$ has terms
\[
 P,\quad W^*\otimes P(-2),\quad S\otimes P(-3),\quad
 S^*\otimes P(-5),\quad W\otimes P(-6),\quad P(-8)
\]
in homological degrees zero through five. The first maps can
be normalized by $d_1(\zeta)\alpha=Q_\alpha$ and
$d_2(\zeta)s=B(\zeta,s)^\flat$.
\end{lemma}
\begin{proof}
Twist the projective resolution in
\cite[Corollary~4.3, or Corollary~4.6 in the preprint]{KuznetsovSpinor}
by $\mathcal O(j)$ for $j\ge0$. Each line bundle in the resolution on
$\mathbb P^{15}$ has degree at least $j-8>-16$, so all these terms
are acyclic in positive degrees. Taking sections gives the graded
resolution and $H^{i}(\mathcal P,\mathcal O(j))=0$ for $i>0$.
Degrees zero and one give \eqref{eq:pure-cohomology}.
The Fierz identity
$\eta(B(\zeta,\zeta),B(\zeta,s))=0$ of
Appendix~\ref{app:spin-conventions} gives the asserted linear syzygies.
The map from $S$ to the space of syzygies is nonzero and equivariant,
hence injective by irreducibility. The resolution gives dimension
sixteen, so these are all the linear syzygies.
\end{proof}

\begin{proposition}\label{prop:even-table}
For even $k\ge0$ the following table lists the nonzero cohomology
groups and their boost representations.
\[
 \setlength{\arraycolsep}{7pt}
 \renewcommand{\arraystretch}{1.16}
 \begin{array}{@{}cccc@{}}
 k & j & \dim & H^j(\mathcal P,\Lambda^k K)\\ \hline
 0 & 0 & 1 & \C_0\\
 2 & 1 & 9 & E_8^*\oplus\C_2\\
 4 & 2 & 7 & \C_0^{\,7}\\
 6 & 2 & 1 & \C_2
 \end{array}
\]
\end{proposition}
\begin{proof}
Put $U_q=\operatorname{Ann}_{S^*}(q)$. As $[q]\notin\mathcal P$,
$U_q\otimes\mathcal O\to\mathcal O(1)$ is surjective with kernel
$K$. The exterior resolution of $\Lambda^kK$ has terms
$\Lambda^{k-j}U_q\otimes\mathcal O(j)$ in positions $0\le j\le k$.
These are acyclic in positive degrees by the preceding proof. GAGA
identifies their algebraic and analytic cohomology. The global
sections form the internal degree-$k$ Koszul complex on $U_q$
with coefficients in $R$. A basis of $U_q$ is a regular sequence of linear forms in $P$,
so its Koszul complex resolves the coordinate ring
$P/(U_q)=\C[t]$ of the line $\zeta=tq$. Exterior degree $k-j$
is the homological degree, giving
\begin{equation}\label{eq:even-tor}
 H^j(\mathcal P,\Lambda^k K)
 \simeq\operatorname{Tor}^P_{k-j}(R,\C[t])_k .
\end{equation}
This computation also applies for $k>\operatorname{rank}K$.

The resolution is locally split exact at $q$, off the cone. The
ranks of $d_1(q),\dots,d_5(q)$ are $1,9,7,9,1$. If $a_i$ are the
shifts $0,2,3,5,6,8$, then $d_i(tq)=t^{a_i-a_{i-1}}d_i(q)$.
In degree $k$, evaluation at $t=1$ identifies the underlying complex
of vector spaces with the truncation $a_i\le k$ at $q$. We retain
$t^{k-a_i}$ for boost weights. Only the last retained term can
contribute.
For $k=0,2,4,6$ this term has homological degree $0,1,2,4$,
respectively. For $k\ge8$ we recover the entire exact complex.

For $k=2$ the kernel is $\operatorname{Ann}_{W^*}B(q,q)
=E_8^*\oplus\C e_+^\flat$, with $e_+^\flat=\eta(e_+,\cdot)$
of weight two. For $k=4$ the kernel lies in $S\otimes\C t$.
By triality $d_2(q)$ maps $S_8^-$ isomorphically to $E_8^*$ and
maps $S_8^+$ onto $\C e_+^\flat$. The kernel in $S$ has weight
one, cancelled by $t$ of weight $-1$. For $k=6$ the kernel in $W$
is the image of $d_5(q)$. The last generator is spin invariant
and $d_5$ is quadratic, so this line has weight two.
\end{proof}

\subsection{Quadratic classes and the inverse}
\begin{proposition}\label{prop:projection-obstruction-explicit}
For $\alpha\in\operatorname{Ann}_{W^*}B(q,q)$ put
\begin{equation}\label{eq:alpha-quadratic-primitive}
 R_i^\alpha=s\,\alpha B(q,\theta)-\eps_i b^\alpha,\qquad
 C_{ij}^\alpha=R_j^\alpha-R_i^\alpha=(\eps_i-\eps_j)b^\alpha .
\end{equation}
The differences are basic and give an equivariant isomorphism
\begin{equation}\label{eq:nine-class-splitting}
 E_x^*\oplus E_y^*\oplus\C e_+^\flat
 \xrightarrow{\ \sim\ }H^1(\mathcal P,\Lambda^2 K),\qquad
 \alpha\longmapsto c^\alpha=[C^\alpha].
\end{equation}
The primary obstruction to projecting $\mathscr Y$ onto its
reduction is $\sum_\mu\partial_{x^\mu}\otimes c^{x^\mu}$, with
the classes pulled back to $V\times\mathcal P$.
\end{proposition}
\begin{proof}
The factors in $C_{ij}^\alpha$ have opposite homogeneities in
$\zeta$. Left contraction gives
\[
 \iota_\zeta R_i^\alpha=-\alpha B(\zeta,\theta),\qquad
 \iota_q R_i^\alpha=\alpha B(q,\theta).
\]
Consequently the differences lie in $\Lambda^2K$ and are annihilated
by $d_\zeta,Q_q$. These two contractions characterize the primitives
modulo $\Lambda^2K$, so the classes are independent of all choices
and natural under transformations preserving $B$ and the line $\C q$.
If $C^\alpha$ is a coboundary, subtracting local sections of
$\Lambda^2K$ from $R_i^\alpha$ gives a global, hence constant,
alternating form $A$ on $S$. Then $A(\zeta,-)=-\alpha B(\zeta,-)$
for every pure $\zeta$. Pure spinors span $S$, so symmetry forces
$\alpha B=0$ and hence $\alpha=0$. The dimensions agree by
Proposition~\ref{prop:even-table}.

By \eqref{eq:even-overlap}, $\widehat x_j-\widehat x_i=C^x_{ij}$.
The difference of the local lifts of $f(x)$ is therefore
$\sum_\mu\partial_\mu f\,C_{ij}^{x^\mu}$ modulo $\mathcal J_Y^3$.
The projection to $\mathcal P$ is global, so there are no other
components of the obstruction \cite{DonagiWittenNonProjected,GreenHolomorphic}.
\end{proof}

\begin{corollary}\label{prop:nonprojected}
On connected $V$ only constant holomorphic functions of $x$ lift
globally modulo $\mathcal J_Y^3$. In particular $\mathscr Y$ is
non-projected.
\end{corollary}
\begin{proof}
On every fibre independence of the $c^{x^\mu}$ forces $df=0$.
A projection would lift all coordinate functions.
\end{proof}

Let $M$ run over the eight coordinate covectors $dw^M$ of $E_8$,
and write $c^M=[C^M]$. For a bundle $L$ on $\mathcal P$, proper
base change, Leray and Cartan's theorem~B on the Stein base give
\begin{equation}\label{eq:product-conormal-cohomology}
 H^j(V\times\mathcal P,\operatorname{pr}_{\mathcal P}^*L)
 \simeq\mathcal O(V)\otimes_\C H^j(\mathcal P,L).
\end{equation}
Fix a reduced evaluation frame. Local lifts have transitions
$G_{ij}G_{jk}=G_{ik}$ with identity reduction. Their quadratic
terms $a_{ij}=(G_{ij}-1)\bmod\mathcal J_Y^4$ form an additive
cocycle, well defined up to coboundary. The normalized boost
action makes its class invariant. Hence there are unique
holomorphic matrices $U_M$ with
\begin{equation}\label{eq:framed-quadratic-class}
 [a]=\sum_M U_M c^M.
\end{equation}

\begin{proposition}\label{prop:framed-quadratic-inverse}
With a reduced evaluation frame fixed, graded bundles through degree
two up to frame-preserving isomorphism correspond to arbitrary
holomorphic pairs
$A=\sum_\mu U_{x^\mu}dx^\mu$, $\phi=\sum_\mu U_{y^\mu}dx^\mu$.
A passive change $e'=eh$ gives $A'=h^{-1}Ah+h^{-1}dh$ and
$\phi'=h^{-1}\phi h$. The corresponding active gauge from
$(A,\phi)$ to $(A',\phi')$ is $g=h^{-1}$. Allowing changes of reduced frame, each
gauge isomorphism lifts uniquely.
\end{proposition}
\begin{proof}
The matrices $1+\sum_M U_M(\widehat x_i)C^M_{ij}$ realize the
class modulo $\mathcal J_Y^4$. A change of reduced frame acts by
$G'_{ij}=h(\widehat x_i)^{-1}G_{ij}h(\widehat x_j)$, so the
coordinate shift adds exactly $\sum_\mu h^{-1}\partial_\mu h\,c^{x^\mu}$.
For a prescribed gauge isomorphism the mismatch of the local lifts
thus has zero class. Its correcting zero-cochain is unique since
$H^0(\mathcal P,\Lambda^2 K)=0$, and uniqueness gives equivariance.
In particular representatives of the same class are isomorphic
over the identity. Invariant local frames can be obtained by
circle averaging as in Proposition~\ref{prop:finite-determination}.
\end{proof}

\subsection{The quartic product}
The classes $c^\alpha$ have cohomological degree one and even
exterior degree. Thus cup product followed by exterior multiplication
defines the alternating map
\begin{equation}\label{eq:quartic-cup-map}
 \mu_q:\Lambda^2 E_8^*\longrightarrow H^2(\mathcal P,\Lambda^4 K),
 \qquad \alpha\wedge\beta\longmapsto c^\alpha\smile c^\beta .
\end{equation}

\begin{proposition}\label{thm:quartic-conormal}
For every regular parameter, the map \eqref{eq:quartic-cup-map}
is surjective and
\[
 \ker\mu_q=\{f\in\Lambda^2E_8^*:\cl(f)q=0\}
          =\mathfrak{spin}(7,\C)_q .
\]
The product of $c^{e_+^\flat}$ with any of the nine quadratic
classes vanishes.
\end{proposition}
\begin{proof}
In $\mathcal K=\Lambda^\bullet U_q\otimes P$ with
$\delta_0=\iota_{\zeta'}$, the element $b^\alpha$ of
\eqref{eq:universal-b} satisfies $\delta_0b^\alpha=Q_\alpha$.
Over $R$ this is a cycle. With total differential
$\check\delta+(-1)^h\delta_0$ in \v Cech degree $h$, the differential
of $-\eps_i b^\alpha$ is $C^\alpha-b^\alpha$ on the pure cone.
In even internal degree $k$ the exterior degree $k-j$ has the
parity of the resolution degree $j$. Thus exterior and polynomial
multiplication give a product on these resolutions, with the
usual sign $(-1)^{jh'}$ when passing a cochain of \v Cech degree
$h'$. Both $b$-representatives have \v Cech degree zero, so
$b^\alpha b^\beta$ represents the cup product with no extra sign.

To evaluate this cycle in $F_\bullet\otimes_P\C[t]$, let $J_\bullet$
be the Koszul complex of the ten quadrics, with generators
$e_\alpha$ and $d e_\alpha=Q_\alpha$. There is a chain map
$J_\bullet\to F_\bullet$ equal to the identity in degrees zero and one.
We specify its degree-two component. For $f=\alpha\wedge\beta$, define
$A_f w=\alpha(w)\beta^\sharp-\beta(w)\alpha^\sharp$, and denote the
infinitesimal spin action by $\rho_{\rm sp}$. With the normalization
$d_2(\zeta)s=B(\zeta,s)^\flat$, use
\[
 e_\alpha\wedge e_\beta\longmapsto 2\rho_{\rm sp}(A_f)\zeta .
\]
Indeed equivariance gives
$2B(\zeta,\rho_{\rm sp}(A_f)\zeta)^\flat
 =Q_\alpha\beta-Q_\beta\alpha$.
Exactness of $F_\bullet$ in positive degrees and freeness of
$J_\bullet$ extend the map. We require neither exactness of $J_\bullet$ nor
a multiplication on $F_\bullet$.

Each $b^\alpha-e_\alpha$ is closed in $\mathcal K\otimes_P J_\bullet$.
Multiply the two cycles there and then apply the chain map to obtain
a cycle in $\mathcal K\otimes_P F_\bullet$. Both factors of this
last complex are bounded free resolutions. Augmenting either one is
therefore a quasi-isomorphism. The respective images of the cycle are
\[
 b^\alpha b^\beta\ \text{ in }\mathcal K\otimes_P R,\qquad
 2t\,\rho_{\rm sp}(A_f)q\ \text{ in }\C[t]\otimes_P F_\bullet .
\]
For the second augmentation the $b$ terms vanish and the two
minus signs on the $e$ terms cancel. In internal degree four there
are no boundaries from $F_3$, whose smallest internal degree is five.
For $f\in\Lambda^2 E_8^*$ the spin action is a fixed nonzero multiple
of $\cl(f)$ on $S_8^+$. By linearity the kernel is the stated
annihilator. Its dimension is $21$, so the rank is seven, the entire
target. The last assertion follows from the boost weights in
Proposition~\ref{prop:even-table}.
\end{proof}

\subsection{The first nonlinear obstruction}
\begin{proposition}\label{prop:framed-quartic}
Let $U_M(x)$ be arbitrary holomorphic matrix functions on $V$. Set
$\partial_{x^\mu}=\partial_\mu$, $\partial_{y^\mu}=0$ and define
\[
 \mathcal F_{MN}
 =\partial_MU_N-\partial_NU_M+[U_M,U_N].
\]
The quadratic transitions $1+\sum_M U_M(\widehat x_i)C^M_{ij}$ modulo
$\mathcal J_Y^4$ extend to transition matrices modulo $\mathcal J_Y^6$
exactly when the associated pair $(A,\phi)$ satisfies \eqref{eq:KW}.
Any two lifts are related by a unique change of frame equal to the
identity through degree two. With the product convention of Proposition~\ref{thm:quartic-conormal},
the obstruction class is
\begin{equation}\label{eq:quartic-field-obstruction}
 \frac12\sum_{M,N}\mathcal F_{MN}(x)\,c^M\smile c^N
 \ \in\ \mathfrak{gl}_n\otimes\mathcal O(V)
       \otimes H^2(\mathcal P,\Lambda^4K).
\end{equation}
\end{proposition}
\begin{proof}
Set $P_{ij}=\sum_M U_M(\widehat x_i)C^M_{ij}$ on ordered overlaps
and use inverses on reversed overlaps. In the $i$th chart the
degree-four part of $(1+P_{ij})(1+P_{jk})-(1+P_{ik})$ is
\[
 D_{ijk}=\sum_{M,N}(\partial_M U_N+U_MU_N)\,C^M_{ij}C^N_{jk}.
\]
The derivative comes from Taylor expansion at $\widehat x_i$
using \eqref{eq:even-overlap}. Adding a quartic cochain $k$
changes $D$ by $\check\delta k$. The product cover is Stein,
so the obstruction is $[D]$. In fact the product
$C^M_{ij}C^N_{jk}=-(\eps_i-\eps_j)(\eps_j-\eps_k)b^Mb^N$
is already alternating in $M,N$. Antisymmetrizing the coefficient gives
\eqref{eq:quartic-field-obstruction}. Propositions~\ref{thm:quartic-conormal}
and~\ref{prop:Clifford-KW} identify its vanishing with \eqref{eq:KW}.
Two lifts differ by a quartic one-cocycle, necessarily a coboundary
by \eqref{eq:product-conormal-cohomology} and
Proposition~\ref{prop:even-table}. The correcting zero-cochain is
unique since $H^0(\mathcal P,\Lambda^4K)=0$. For invariant data
average the corrections over the compact circle.
\end{proof}

\section{Finite determination of the Ward data}\label{sec:finite}
Put $I=(\mathcal J_Y^2)_{\rm ev}$. The groupoid $\mathsf W_{\le2p}$
uses $\mathcal O^e/I^{p+1}$ with the same fibre and boost conditions.
We work near a complete incidence fibre.

\begin{proposition}\label{prop:finite-determination}
Restriction induces equivalences
\[
 \mathsf W\xrightarrow{\ \sim\ }\mathsf W_{\le4},\qquad
 \mathsf W^{\rm un}\xrightarrow{\ \sim\ }\mathsf W^{\rm un}_{\le6}.
\]
In either case restriction from any level at least two to level
two is fully faithful.
\end{proposition}
\begin{proof}
After shrinking $V$, choose a reduced evaluation frame. On each
invariant Stein chart it lifts through the successive nilpotent
ideals by Cartan's theorem~B. For graded objects average the lifted
basis over the compact circle. Its reduction is unchanged, so it
is still a frame, and holomorphicity extends invariance to $\C^\times$.
The same averaging applies to cochains on intersections.

At step $p\ge2$ the square-zero kernel is
$I^p/I^{p+1}=\operatorname{pr}_{\mathcal P}^*\Lambda^{2p}K$.
The triple defect of lifted transitions is an additive two-cocycle
with matrix coefficients in this kernel, by associativity and
triviality of the reduced transitions. A correction changes it
by a coboundary. For an arrow from $G'$ to $G$,
lift its local matrices to $h_i$. The differences
$E_{ij}=G_{ij}h_j-h_iG'_{ij}$ lie in the same kernel. The two
transition laws give $E_{ik}=E_{ij}+E_{jk}$ since both reduced
systems are the identity. Changing $h_i$ by $a_i$ in the kernel
adds $a_j-a_i$ to $E_{ij}$. Thus the obstruction for an arrow
lies in $H^1$ and its ambiguity in $H^0$. Invariant coboundaries
have invariant primitives by averaging.

By Proposition~\ref{prop:even-table} and
\eqref{eq:product-conormal-cohomology}, $H^0,H^1$ vanish at every
such step. Thus arrows lift uniquely. Invariant $H^2$ vanishes
for $p\ge3$ and all of $H^2$ vanishes for $p\ge4$. The filtration
ends at degree fourteen, proving both equivalences.
\end{proof}

\begin{corollary}\label{cor:direct-quotient}
Graded Ward germs are equivalent to holomorphic KW germs.
\end{corollary}
\begin{proof}
Proposition~\ref{prop:framed-quadratic-inverse} identifies level two
with pairs and their gauge isomorphisms. By
Propositions~\ref{prop:framed-quartic} and~\ref{prop:finite-determination}
the image of full restriction is precisely the pairs satisfying
\eqref{eq:KW}. Uniqueness of the lifted arrows gives compatibility
with composition.
\end{proof}

In rank one $A=x^1dx^2$, $\phi=0$ satisfies the moment
condition but fails at least one duality projection for every parameter. Conversely $A=0$, $\phi=x^1dx^1$
has $X=Y=0$ but $\mathsf m=-1$, detected by
$\mu_q(dx^1\wedge dy^1)\ne0$.

\subsection{Compact reality}\label{sec:real}
Take $u,v$ real on a conjugation-invariant polydisc centred at a
real point. Majorana--Weyl conjugation fixes $q$ and makes $B$
real (Appendix~\ref{app:spin-conventions}). Multiplicative
conjugation of $x,\theta,[\zeta]$ preserves the distribution
and induces an antiholomorphic involution $\tau$ of the quotient
intertwining boosts $z$ and $\bar z$.

A compact-real structure is an antiholomorphic involution $\rho$
of the frame torsor over $\tau$ with
$\rho(pg)=\rho(p)(\bar g^{\,t})^{-1}$ and
$\rho(z\cdot p)=\bar z\cdot\rho(p)$. Arrows intertwine $\rho$.
The reduced identification descends to $E_0$ by compactness of
$\mathcal P$. We call $\rho$ \emph{positive} if $E_0$ admits
a fixed frame at every real point.

\begin{proposition}\label{prop:positive}
At full and quartic level the positive Ward groupoid is equivalent
to that of real analytic unitary KW germs.
\end{proposition}
\begin{proof}
In a reduced frame write $\rho(p)=pH$ on the real slice.
Then $\rho^2=1$ gives $H=H^\dagger$, and $pg$ is fixed precisely
when $H=gg^\dagger$. For $H>0$ its positive square root gives a
real analytic fixed frame, which extends holomorphically after
shrinking. Such frames differ by unitary gauges on the real slice.

In a real eigenbasis \eqref{eq:alpha-quadratic-primitive} is real
for real $\alpha$. Conjugate duality sends $G_{ij}$ to
$((\tau^*\overline{G_{ij}})^t)^{-1}$ and $U_M(x)$ to
$-\overline{U_M(\bar x)}^{\,t}$. In the fixed frame the coefficients
are therefore skew-Hermitian on the real slice. Conversely, locally
complexify a real analytic unitary solution. The reduced identity
identifies its coefficients with their conjugate duals. It lifts
uniquely to a real identification whose square is the identity
by the same uniqueness. This argument works at both levels and
identifies real arrows with unitary gauges. Taking determinants
takes the quadratic coefficients to their traces, so a real unit
trivialization of the determinant Ward line amounts to a unit
parallel determinant section with $\operatorname{tr}\phi=0$.
\end{proof}

\subsection{The sextic obstruction without the grading}
Write $\ell_+=e_+^\flat$ and $D_\mu=\partial_\mu+[A_\mu,\cdot]$.
The ninth quadratic coefficient $\Psi$ in $\Psi c^{\ell_+}$
transforms by conjugation.

\begin{proposition}\label{prop:sextic}
For a holomorphic KW germ and any holomorphic adjoint field $\Psi$,
the ungraded quadratic class extends through degree four.
There is a generator $\omega_q$ of $H^2(\mathcal P,\Lambda^6 K)$,
independent of the fields and matrix size, for which the next
obstruction is
\begin{equation}\label{eq:null-laplacian}
 \begin{aligned}
 \Omega_6&=(\mathcal L_{A,\phi}\Psi)\otimes\omega_q,\\
 \mathcal L_{A,\phi}\Psi&=\sum_{\mu=1}^4
 \bigl(D_\mu D_\mu\Psi+[\phi_\mu,[\phi_\mu,\Psi]]\bigr).
 \end{aligned}
\end{equation}
Thus ungraded Ward germs correspond to triples satisfying
\eqref{eq:KW} and $\mathcal L_{A,\phi}\Psi=0$, with gauge
isomorphisms. A normalized grading exists exactly when $\Psi=0$
and is then unique.
\end{proposition}
\begin{proof}
All cups involving $c^{\ell_+}$ vanish by
Proposition~\ref{thm:quartic-conormal}, so the quartic test is
unchanged. Two quartic lifts are related by a frame change trivial through
degree two. Lift this change locally to degree six. It acts trivially
on the defect in $I^3/I^4$, and changing the sextic representatives
adds a coboundary. Thus the obstruction depends only on the
quadratic datum.

\smallskip\noindent\emph{Step 1. A necessary equation for full lifts.}
Suppose a full lift exists. By
Proposition~\ref{prop:reduced-fibre-criterion} its pullback has an
evaluation frame, giving $G_{ij}=H_i^{-1}H_j$. Choose the quadratic
representative of \eqref{eq:framed-quadratic-class} with the ninth
term added. We may take
\[
 H_i=1+\sum_M U_M R_i^M+\Psi R_i^{\ell_+}+O(\theta^4).
\]
Indeed the discrepancy in degree two is a global function on the
product, independent of $\zeta$ by compactness, and is removed by
changing the evaluation frame. Since $d_\zeta G_{ij}=0$, the
matrices $-(d_\zeta H_i)H_i^{-1}$ agree and define a section of
$\mathcal O(1)$ along $\mathcal P$. Write it as $\zeta^a\mathcal A_a$
and put $\nabla_a=D_a+\mathcal A_a$.

Use lower-case Roman indices $m,n$ for all ten vector directions
and set unused ordinary derivatives to zero. The multiplication
operator $(\zeta^a\nabla_a)^2-B^\mu(\zeta,\zeta)\partial_\mu$
vanishes on the pure cone, where $\zeta^a\nabla_a$ annihilates
each invertible $H_i$. Expanding it in the ten independent
quadrics gives
\[
 \{\nabla_a,\nabla_b\}=\gamma^m_{ab}\nabla_m,\qquad
 \gamma^m=2B^m,\qquad \nabla_m=\partial_m+\mathcal A_m .
\]
By $\iota_\zeta R_i^\alpha=-\alpha B(\zeta,\theta)$ the linear
term of $\zeta^a\mathcal A_a$ is
$(\mathcal A+\Psi\ell_+)B(\zeta,\theta)$, where
$\mathcal A=\sum_M U_Mdw^M$. Comparing degree zero in the
anticommutator recovers $\mathcal A+\Psi\ell_+$ as the body
of the even connection.

Lemma~\ref{lem:body-YM} below derives the Yang--Mills equation for
this body directly from the graded Jacobi identities. Since
$\ell_+(e_-)=1$ and $\ell_+(e_+)=0$, the reduced body has
$\mathcal A_-=\Psi$, $\mathcal A_+=0$. Thus
$F_{x^\mu,-}=D_\mu\Psi$ and $F_{y^\mu,-}=[\phi_\mu,\Psi]$.
With the two null indices paired by $\eta$, the $e_-$ component
of Yang--Mills is $\mathcal L_{A,\phi}\Psi=0$.

\smallskip\noindent\emph{Step 2. Order and weight of the obstruction.}
Let $U$ collect the nine coefficients, including $\Psi$, and write
$P_{ij}=\sum_M U_M C^M_{ij}$, with zero internal and null derivatives.
The quartic defect $D$ lies entrywise in the finite span of the
cochains $C^M_{ij}C^N_{jk}$. On the subspace of coboundaries in this
span choose a weight-preserving right inverse to $\check\delta$.
Indeed, lift a weight basis and project each primitive onto the
corresponding circle Fourier mode. Extend by zero on a weight-stable
complement. Applied entrywise, this gives a solution $\kappa$ of
$\check\delta \kappa=-D$, linear in $\partial U$ and $UU$, with scalar
cochains independent of the rank.

On ordered overlaps lift $\kappa_{ij}$ homogeneously in $\xi_i$ and set
$G_{ij}=1+P_{ij}+\kappa_{ij}$ with coefficients at $\widehat x_i$.
On $i<j<k$ the error $G_{ij}G_{jk}-G_{ik}$ starts in degree six,
so right multiplication by $G_{ik}^{-1}$ leaves its leading term
unchanged. Express all odd variables in chart $i$ and evaluate
all coefficients on the right at $\widehat x_i$. Then
\[
 (G_{ij}G_{jk}-G_{ik})_{[6]}
 =\sum_\mu C_{ij}^{x^\mu}\partial_\mu \kappa_{jk}
     +P_{ij}\kappa_{jk}+\kappa_{ij}P_{jk}.
\]
Indeed the odd changes are linear and independent of $x$. The common
odd factor $\eps_i-\eps_j$ gives $C^\alpha_{ij}C^\beta_{ij}=0$.
This kills the second Taylor term of $P_{jk}$ and the product of its
first Taylor term with $P_{ij}$.

The possible coefficients are $\partial^2 U$, $U\partial U$,
$(\partial U)U$ and $U^3$. Each occurrence of $\Psi$ or one of its
derivatives contributes weight two to the accompanying cochain.
All other directions have weight zero. Each weight component of the
defect is a cocycle, and the target has only weight two. Only terms
with exactly one occurrence of $\Psi$ or its derivatives can contribute.
It follows that $\Omega_6$ is linear in $\Psi$, of order at most two.
Its second-order symbol is $h(\xi)\operatorname{Id}$ for a constant
quadratic form $h$ valued in $H^2(\mathcal P,\Lambda^6 K)$.
Indeed the second jets of $\Psi$ vary freely, so their coefficients
are cocycles separately. Only $\partial^2\Psi$ contributes to the
symbol, with the same scalar cochains in each entry for every rank
and background.

\smallskip\noindent\emph{Step 3. Identification by Cauchy data.}
In rank one with $A=\phi=0$, take $\Psi_H(x)=x^tHx/2$ for any
complex symmetric matrix $H$. On this background the weight count
in Step~2 leaves only second derivatives of $\Psi_H$. Thus the
obstruction is a constant germ $S(H)$ in the obstruction line,
linear in $H$. If $S(H)=0$ it vanishes on a neighbourhood, and
Proposition~\ref{prop:finite-determination} gives a full lift, so
Step~1 gives $\operatorname{tr}H=0$. Thus
$\ker S\subseteq\ker\operatorname{tr}$. Since the target is
one-dimensional and the trace is nonzero as a functional,
$S(H)=\omega_q\operatorname{tr}H$ for a fixed $\omega_q\ne0$.
Step~2 now determines the principal part in every rank and on
every KW background.

Write $\Omega_6=(M\Psi)\otimes\omega_q$. Then
$M-\mathcal L_{A,\phi}$ has order at most one. The primitives in
Step~2 are fixed independently of $x$, so $M$ has holomorphic
coefficients. Its scalar principal symbol makes $x^4=\mathrm{const}$
noncharacteristic. Cauchy--Kowalevski gives local solutions of
$M\Psi=0$ with arbitrary first jet at any point, by prescribing
$(\Psi,\partial_4\Psi)$ on that hyperplane. Each solution
lifts fully by Proposition~\ref{prop:finite-determination} and
hence solves $\mathcal L_{A,\phi}\Psi=0$ by Step~1. Therefore
$M=\mathcal L_{A,\phi}$. Full faithfulness at level two
identifies the arrows.

Finally a normalized grading forces $\Psi=0$ by weight. When it
vanishes, transport the grading of the graded lift along the unique
isomorphism over a fixed quadratic identification. Two such actions
differ at each group element by an automorphism trivial on the
reduction. Its first nonzero term would give a nonzero section of
some $\Lambda^{2p}K$ with $p>0$, impossible by
Proposition~\ref{prop:even-table}.
\end{proof}

For $A=\phi=0$ in rank one, $\Psi=(x^4)^2$ gives
$\Omega_6=2\omega_q\ne0$, proving sharpness of the ungraded bound.
With the same background, $\Psi=x^1T$ for constant $T\ne0$
gives a nonparallel solution. This distinguishes $\Psi$ from the scalar
$\sigma$ in \cite[\S3.2, (3.30)--(3.31)]{KW}, which at regular
parameters is parallel and commutes with $\phi$.

For a related second-order constraint on $\phi^{14}$ at one
endpoint see \cite[\S\S4.2 and 5, (5.1)]{DKP}. Our sextic
test works at every regular parameter.

\subsection{Deformations}\label{sec:deform}
\begin{corollary}\label{cor:artin}
The graded correspondence identifies the deformation groupoids of
a solution germ and its Ward bundle over finite-dimensional commutative
local $\C$-algebras with residue field $\C$ and no odd parameters.
\end{corollary}
\begin{proof}
Fix the special fibres. For a coefficient algebra $B_0$ with maximal
ideal $\mathfrak m$, a reduced evaluation frame lifts through the
powers of $\mathfrak m$ since $H^1(V\times\mathcal P,\mathcal O)=0$.
Normalize the boost on the evaluation at odd degree zero over $B_0$.
The conormal calculations tensor with $B_0$, and extraction of the
quadratic class and unique lifting of arrows commute with base change.
The proof of Corollary~\ref{cor:direct-quotient} now applies over $B_0$.
\end{proof}

For a graded Ward bundle $\mathcal V$ put
$\mathcal B=\mathscr{E}nd(\mathcal V)_{\rm ev}$,
$\mathfrak g=\operatorname{End}(E_0)$ and $H_q=H^2(\mathcal P,\Lambda^4 K)$.

\begin{proposition}\label{prop:deformation}
On a sufficiently small polydisc $V$, $H^j(\mathscr Y,\mathcal B)_0$
is naturally the degree-$j$ cohomology of
\begin{equation}\label{eq:deformation}
 \Gamma(\mathfrak g)\xrightarrow{\ d_{\mathcal A}\ }
 \Gamma(\mathfrak g\otimes E_8^*)\xrightarrow{\ \mu_q d_{\mathcal A}\ }
 \Gamma(\mathfrak g\otimes H_q).
\end{equation}
Here sections are holomorphic and the adjoint covariant exterior
derivative uses zero internal partial derivatives. The degree-two
cohomology vanishes on passage to germs.
\end{proposition}
\begin{proof}
Filter by $I^p\mathcal B$. The graded pieces are
$\operatorname{pr}_V^*\mathfrak g\otimes
\operatorname{pr}_{\mathcal P}^*\Lambda^{2p}K$.
By \eqref{eq:product-conormal-cohomology} and
Proposition~\ref{prop:even-table}, the weight-zero first page has
only the terms $E_1^{p,0}$ for $p=0,1,2$, precisely the three
spaces in \eqref{eq:deformation}. The quadratic part of
$G_{ij}h(\widehat x_j)G_{ij}^{-1}-h(\widehat x_i)$ gives
$\partial_Mh+[U_M,h]$. Varying the transitions by
$(1+\epsilon\sum a_M C^M_{ij})G_{ij}$ with $\epsilon^2=0$
gives the twisted \v Cech coboundary as the first variation of the
triple defect. Its quartic class is the variation of
\eqref{eq:quartic-field-obstruction}, namely $\mu_q d_{\mathcal A}a$.
The composite vanishes since $\mu_q[\mathcal F,h]=0$.

There are no higher differentials on the invariant row. To justify
passage to invariants, take the generalized eigenspace of eigenvalue
one for the boost $z=2$. This operation is exact since the first
page has only eigenvalues $1,4$ and the filtration is finite. In each
total degree the generalized eigenspace on the abutment has at
most one nonzero graded piece. It is therefore equivariantly
isomorphic to that piece, on which the whole boost acts trivially.

Finally identify the target with the seven KW components by
\eqref{eq:Clifford-KW-identity} and Proposition~\ref{thm:quartic-conormal}.
In the inhomogeneous linearization set $\dot A_4=0$. Twice the
$4i$ components of the projected equations give three blocks
$\left(\begin{smallmatrix}u&v\\v&-u\end{smallmatrix}\right)$ on
$(\partial_4\dot A_i,\partial_4\dot\phi_i)$, of determinant
$-(u^2+v^2)$. The moment equation determines
$-\partial_4\dot\phi_4$. Cauchy--Kowalevski gives a solution for
every holomorphic right-hand germ.
\end{proof}

\section{The eight-dimensional correspondence and reduction}\label{sec:eight-new}
Let $H=\Spin(7,\C)_q\subset\Spin(8,\C)$ and let $X_8$ have affine
charts modelled on $E_8$ with compatible constant lifts of their
linear changes to $H$. In affine coordinates $w^M$ the two fields are
\[
 d_\zeta^{(8)}=\iota_\zeta+\sum_M B^M(\zeta,\theta)\partial_{w^M},
 \qquad Q_q^{(8)}=\iota_q-\sum_M B^M(q,\theta)\partial_{w^M}.
\]
Since $B(q,q)_{E_8}=0$, the charts of Section~\ref{sec:charts}
apply with all eight coordinates. The lifts preserve the distribution
and boost, giving a quotient $\mathscr Y_q^{(8)}(X_8)$ of dimension
$18|14$ whose reduction is the associated $\mathcal P$-bundle.
Use Definition~\ref{def:graded-Ward} on each chart.

\begin{theorem}\label{thm:eight-global}
There are natural equivalences
\begin{equation}\label{eq:eight-global}
 \mathsf W^{(8)}_q(X_8)\xrightarrow{\ \sim\ }
 \mathsf W^{(8)}_{q,\le4}(X_8)\xrightarrow{\ \sim\ }
 \{(E,\nabla)\text{ on }X_8:\ \cl(F_\nabla)q=0\}.
\end{equation}
The level-two groupoid describes all holomorphic rank-$n$ bundles
with holomorphic connection and their connection-preserving isomorphisms.
\end{theorem}
\begin{proof}
On a polydisc with a reduced evaluation frame the shifts are
$\widehat w_j^M-\widehat w_i^M=C^M_{ij}$ for all eight indices.
The proof of Proposition~\ref{prop:framed-quadratic-inverse}
now gives $U\mapsto h^{-1}Uh+h^{-1}dh$ for $U=\sum U_Mdw^M$
and a unique lift of each connection isomorphism. In
Proposition~\ref{prop:framed-quartic} the Taylor term uses all
eight derivatives, so the obstruction is $\mu_q(dU+U\wedge U)$.
Its vanishing is precisely $\cl(F_\nabla)q=0$. The remaining
extensions follow from Proposition~\ref{prop:finite-determination}.

Both $\alpha\mapsto c^\alpha$ and $\mu_q$ are $H$-equivariant.
Under an affine chart change the transformed and freshly chosen
quadratic primitives have the same two contractions in
Proposition~\ref{prop:projection-obstruction-explicit}. Their
difference lies in $\Lambda^2 K$, so their cocycles differ only
by a coboundary. Consequently extraction commutes with chart changes.
Given a global connection, construct the corresponding local
objects at the indicated level. On overlaps the connection
identifications lift locally to unique arrows. They agree on
intersections and obey the cocycle condition by uniqueness.
This glues objects, arrows and extensions from level four.

Adding auxiliary polydisc parameters with no coordinate shifts
gives holomorphic lifts of holomorphic families of arrows.
Using only $x$ shifts gives descent on any open $V\subset E_x$.
\end{proof}

For real $q$ use complexified charts along a real analytic flat
eight-manifold with lifts to $\Spin(7)_q$. The proof of
Proposition~\ref{prop:positive} applies in these charts and
the real identifications glue by uniqueness. Positive germs
correspond to real analytic unitary connections satisfying
$\cl(F_\nabla)q=0$, with the same determinant convention for $SU(n)$.

\begin{proposition}\label{prop:no-planes}
There is no nonzero decomposable bivector $v\wedge w$ on $E_8$
such that $F(v,w)=0$ for all pointwise curvatures satisfying
$\cl(F)q=0$, even for abelian connections over $\C$.
\end{proposition}
\begin{proof}
Every constant allowed two-form is realized by an abelian connection
on a ball. For a spinor $p$ write $D_p(v)=\cl(v)p$ using the metric
identification and use invariant bilinear transposes. Normalize the
pairings so $D_p^tD_p=(p,p)I$, as in Lemma~\ref{lem:Dirac-onshell}.
The annihilator of the allowed forms is the image of the transpose of
$F\mapsto\cl(F)q$. As skew matrices its elements are, up to a fixed
nonzero factor, $D_p^tD_q$ for $p\perp q$. Indeed the scalar part
of the two-vector Clifford product pairs to zero with $p$.
Here $D_q$ is invertible. When $(p,p)\ne0$ the rank is eight.
For nonzero null $p$ the image of $D_p$ is isotropic and has
dimension at most four. Choosing $p'$ with $(p,p')\ne0$ and
polarizing the identity gives
$D_p^tD_{p'}+D_{p'}^tD_p=2(p,p')I$, so the rank is at least four.
A nonzero decomposable bivector has rank two.
\end{proof}
This excludes tests of the form $F(v_\lambda,w_\lambda)=0$
on the given connection. It makes no claim about auxiliary fields
or general linear systems. In particular the two-plane construction
in \cite[\S3.2, (3.13b)]{WolfEight} concerns a different eight-dimensional
system.

\begin{proposition}\label{prop:eight-reduction}
Let $X_8=V\times E_y$ with $V\subset E_x$ open and
$T=(E_y,+)$ acting by translation. Pullback gives an equivalence
\[
 \mathsf W_{[u:v]}(V)\simeq\mathsf W^{(8)}_q(X_8)^T
\]
also at level four. The superscript denotes a holomorphic linearization on
$T\times\mathscr Y^{(8)}_q(X_8)$ satisfying the group law and commuting
with the boost. Arrows are equivariant.
Under \eqref{eq:eight-global} this is the correspondence for KW pairs
on $V$, allowing arbitrary holomorphic bundles.
\end{proposition}
\begin{proof}
Forgetting $y$ intertwines the odd operators and induces
$\pi:\mathscr Y^{(8)}_q(X_8)\to\mathscr Y_{[u:v]}(V)$.
In a chart of Section~\ref{sec:charts} this forgets $\widehat y_i$, whose changes are
translations by $C^{y^\mu}_{ij}$. These shifts are independent of $y$ and
add on triple overlaps. Thus $\pi$ is a principal $T$-bundle, also
after even truncation. In fact there is no section even through degree two
on a nonempty $V$. The reduction of a section would be some $f(x)$
by compactness of $\mathcal P$, and its quadratic correction would
require $c^{y^\mu}=\sum_\nu(\partial_\nu f^\mu)c^{x^\nu}$,
contradicting independence. Restricting equivariant bundles to local
zero sections and identifying the restrictions by translation inverts
pullback, since the group law gives the gluing condition. This uses
the holomorphic action evaluated also at the even nilpotent shifts.
The boost descends and
the complete-fibre condition can be checked on the reduction.

On the field side the translation action identifies each fibre
with the fibre over $(x,0)$. In the resulting equivariant frame
one has
\[
 \nabla=d+A(x)+\sum_\mu\phi_\mu(x)\,dy^\mu,\qquad
 \phi_\mu=\nabla_{\partial_{y^\mu}}-L_{\partial_{y^\mu}},
\]
where $L$ denotes differentiation of sections in the translation
trivialization. Equivariant frame changes depend only on $x$.
The same coefficients occur on pulling back the quadratic class,
since $\pi$ preserves each $C^M_{ij}$.
Proposition~\ref{prop:Clifford-KW} gives exactly \eqref{eq:KW}.
Conversely such a pair on $V$ gives this equivariant connection and
the pullback of its Ward bundle, identified by the quadratic class.
For real parameters conjugation sends a translation by $a$ to one
by $\bar a$, and the descent respects compatible positive structures.
\end{proof}

\begin{proof}[Proof of Theorems~\ref{thm:intro-correspondence}
and~\ref{thm:finite-intro}]
Theorem~\ref{thm:eight-global}, Proposition~\ref{prop:eight-reduction}
and Proposition~\ref{prop:positive} give the correspondence.
The cup product and obstruction are computed in
Propositions~\ref{thm:quartic-conormal} and~\ref{prop:framed-quartic}.
The restriction statements follow from
Proposition~\ref{prop:finite-determination} and the descent of
unique arrows in Theorem~\ref{thm:eight-global}.
\end{proof}

\begin{remark}\label{rem:eight-torus}
On $\C^8/\mathbb Z^8$, take $d\ge2$, $\epsilon_1=-\epsilon_2=1$
and $\nabla=d_{\rm dR}+(2\pi i/d)(x^1dy^1-x^2dy^2)I_{d^2}$ on the
cover. On factor $j$ of $\C^d\otimes\C^d$ let $U_je_k=e_{k+1}$,
$V_je_k=e^{-2\pi i\epsilon_j k/d}e_k$ for $k\in\mathbb Z/d$.
Lift unit shifts of $x^j,y^j$ by $e^{-2\pi i\epsilon_j y^j/d}U_j,V_j$
for $j=1,2$ and the others trivially. They preserve $\nabla$ and
commute as deck maps since $V_jU_j=e^{-2\pi i\epsilon_j/d}U_jV_j$.
The primitive $(1,1)$ curvature annihilates every $q_{u,v}$.
On the real torus the holonomy is unitary and irreducible since
the two pairs generate the full matrix algebra and transport upstairs
is scalar. The absolute first Chern number on the $(x^1,y^1)$-torus
is $d$, so the reduced evaluation bundle is nontrivial.
\end{remark}

\section{Ward extensions across a hyperplane}\label{sec:boundary-ring}

In either dimension work near a complete incidence fibre over
$D=\{r=0\}$ in a flat polydisc $B$ with affine coordinates $(r,z')$
and $g^{-1}(dr,dr)=1$. Put $n_M=\partial_M r$, retaining all eight
indices with zero internal derivatives after reduction. Work with
the even sheaf $\mathcal O^e$ on $B\times\mathcal P$ and normalized
boost throughout.

\subsection{An intrinsic change of the even structure sheaf}
Let $I=\ker(\mathcal O^e\to\mathcal O_{B\times\mathcal P})$ and let
$\mathfrak m$ be the inverse image of the ideal of $D\times\mathcal P$.
For any local lift $r_i$ of a defining function of $D$ set
\begin{equation}\label{eq:pole-ring}
 \begin{gathered}
 \mathcal A_D=\mathcal O^e[I/r_i]
 =\sum_{p=0}^7 r_i^{-p} I^p\subset\mathcal O^e[r_i^{-1}],\\
 N=(I/r_i)\mathcal A_D,\qquad
 \mathfrak d=\mathfrak m\mathcal A_D.
 \end{gathered}
\end{equation}
If $r_j=ur_i+\delta$ for a unit $u$ and $\delta\in I$, then
$r_j/r_i=u+\delta/r_i$ is a unit of $\mathcal A_D$ since $I^8=0$.
Interchanging $i,j$ proves independence of the lift and defining
function. In this affine blow-up chart $N$ is the nilradical
and $\mathfrak d=(r_i)$ is invertible since $r_i$ is a
non-zero-divisor. Off $D$ the even sheaf is unchanged.

For $0\le m<\infty$ let $\mathcal O_{D_m}=\mathcal O_B/(r^{m+1})$.
The quotient $\mathcal A_{D,m}=\mathcal A_D/\mathfrak d^{m+1}$
records the normal jet through order $m$. For the untruncated
algebra write $\mathcal A_{D,\infty}=\mathcal A_D$ and $D_\infty=B$.
In the slice coordinates of \eqref{eq:quotient-even-coordinates}
take $r_i=\widehat r_i$. In this chart $\mathcal A_D$ consists of
even polynomials with terms of degree $2p$ allowed a pole of order
at most $p$. The ideal $N^p$ consists of the terms starting at
degree $2p$. Hence $(r_i^{m+1})\cap N^p=r_i^{m+1}N^p$, and
\begin{equation}\label{eq:pole-graded}
 \operatorname{gr}^p_N\mathcal A_{D,m}
 \simeq
 \bigl(\operatorname{pr}_{\mathcal P}^*\Lambda^{2p}K\otimes
 \operatorname{pr}_B^*\mathcal O_B(pD)\bigr)\big|_{D_m\times\mathcal P}.
\end{equation}
The twist in
\eqref{eq:pole-graded} follows by reducing the ratio of two
defining functions modulo $N$. At finite $m$ the filtration
always uses the image of $N$, even though the quotient by that
image may itself be nonreduced.

\subsection{The scaled connection and the boundary object}
A Ward bundle over $\mathcal A_{D,m}$ means a locally free module
with the same normalized linearization and trivial restrictions
to the complete reduced incidence fibres. The linearization is
trivial on evaluation modulo $N$, including normal jets. This also
defines Ward bundles over $\mathcal A_{D,m}/N^3$. For $SL_n$ all
arrows must preserve a fixed determinant trivialization.

\begin{theorem}\label{thm:pole-ring}
For $0\le m\le\infty$, reduction modulo $N^3$ is an equivalence
of these Ward groupoids. In a frame of the evaluation bundle modulo $N$ the
resulting objects are eight matrices $W_M$ on $D_m$ satisfying
\begin{equation}\label{eq:scaled-eqn}
 \begin{aligned}
  \mu_q(\mathcal R(W))&=0,\\
  \mathcal R(W)_{ML}
   &=r(\partial_M W_L-\partial_L W_M)
     -n_MW_L+n_LW_M+[W_M,W_L] .
 \end{aligned}
\end{equation}
A passive frame change by $g$ acts by
\begin{equation}\label{eq:scaled-gauge}
 W'_M=g^{-1}W_Mg+g^{-1}r\partial_Mg .
\end{equation}
For $m=\infty$ these are precisely the solutions with coefficients
$U_M=W_M/r$ having at most simple poles in the given extension
of the evaluation bundle. For $m=0$ the boundary bundle is
classified by the residue $R=W|_D$ modulo holomorphic conjugation,
subject to
\begin{equation}\label{eq:residue-algebra}
 \mu_q\!\left(\bigl([R_M,R_L]-n_MR_L+n_LR_M\bigr)_{ML}\right)=0 .
\end{equation}
\end{theorem}
\begin{proof}
Reduced base change gives a local evaluation frame, which lifts
modulo $N$ through finite powers of $r$ since
$H^1(\mathcal P,\mathcal O)=0$. At $m=\infty$ use evaluation on
$B$. In this frame the transitions act trivially by conjugation on
each graded kernel in \eqref{eq:pole-graded}. The twists are locally
trivial of weight zero, and finite jets give finitely many copies
of the cohomology on $D$. Proposition~\ref{prop:finite-determination}
therefore gives unique lifting up to unique relative isomorphism
above $N^2/N^3$.

Write $\widehat w_i$ for the shifted base coordinates. Modulo
$N^2$ the transition class has a representative $1+P_{ij}$ with
\[
 P_{ij}=\sum_M W_M(\widehat w_i)\frac{C^M_{ij}}{r_i}.
\]
This follows from the basis in \eqref{eq:nine-class-splitting}
using $1/r$ to trivialize $\mathcal O_B(D)$. The differences of
$g(\widehat w_i)$ yield \eqref{eq:scaled-gauge}. The converse on
arrows follows from the vanishing of $H^0(\Lambda^2K)$ and the
mismatch calculation of Proposition~\ref{prop:framed-quadratic-inverse}.
In the $i$th coordinates, use
$r_j/r_i=1+C^r_{ij}/r_i$. In $N^2/N^3$ the triple defect is
\[
 \sum_{M,L}\bigl(r\partial_M W_L-n_M W_L+W_MW_L\bigr)
       \frac{C^M_{ij} C^L_{jk}}{r_i^2}.
\]
Indeed, shifting $W_L$ by $C_{ij}$ produces $r\partial_M W_L$
after extracting $r_i^{-2}$, and the linear term in
$(1+C^r_{ij}/r_i)^{-1}$ gives $-n_MW_L$. Antisymmetrizing the coefficient in
cohomology gives \eqref{eq:scaled-eqn}. Every $r\partial_M$
preserves $(r^{m+1})$, so this computation applies without a choice
of representatives for the normal jet. In the analytic case
$\mathcal R(W)=r^2\mathcal F(W/r)$, and at $r=0$ all derivative
terms drop out. This proves the theorem.
\end{proof}

These identifications respect determinants, using the trace of
the quadratic class. For a real hyperplane and real parameter they
respect compact reality by conjugate duality and uniqueness of
arrows. For finite jets choose a fixed frame on the real reduction
as in Section~\ref{sec:real}. In any lift the Hermitian matrix is
$I+K'$ with $K'$ nilpotent, so its finite binomial square root
produces a fixed frame. For $m=\infty$ use an analytic square root.

Under $r'=u r$ the representative of the residue becomes
$u|_D R$ and the left side of \eqref{eq:residue-algebra} scales by
$u|_D^2$. We use a fixed oriented unit normal below.

For a divisor pulled back from $V$, adjoining $I/r_i$ in product
charts leaves the translation factor in
Proposition~\ref{prop:eight-reduction} unchanged. The extra
coordinate shifts are now divisible by $r_i$, giving a zero section
on the boundary in these coordinates. Descent by local sections
works at every normal and odd order.

\begin{remark}\label{rem:nonextend}
In rank one take $x^1$ to be a unit tangential coordinate and set
$R_r=x^1$, with all other entries zero.
It satisfies \eqref{eq:residue-algebra}. At order $r$ in
\eqref{eq:scaled-eqn} the curvature coefficient is
$dx^1\wedge dr$, independently of the next coefficient of $W$.
Its Clifford action is invertible. Hence this boundary object
does not extend even to $m=1$. A fixed Nahm model will have a
different extension theory.
\end{remark}

\begin{proposition}\label{prop:associative}
Let the structure group be $SU(2)$ and normalize the real spinor
$q$ to unit length. Where the part of $R$ in the seven slots
orthogonal to $dr$ is nonzero, \eqref{eq:residue-algebra} forces
$R_r=0$. At each such point the conjugacy classes of residues
are the oriented associative three-planes in $(dr)^\perp$ for
the cross product induced by $q$.
\end{proposition}
\begin{proof}
On $H=(dr)^\perp$ the map $v\mapsto\cl(dr)\cl(v)q$ is an
isometry onto $q^\perp$ in the real positive half-spin space
by the Clifford relation. Define
$\cl(dr)\cl(v\times w)q=\cl(v\wedge w)q$.
For orthogonal $v,w$ the right hand side has norm $|v||w|$ and
is orthogonal to the images of $v,w$ by skew-adjointness of the
bivector action. This gives the cross product, with alternating
three-form $\varphi(v,w,u)=(v\times w,u)$.
Let $S_a$ be the seven tangential entries in an orthonormal basis.
The residue equations become
\[
 -S_a+[R_r,S_a]+\tfrac12\sum_{b,c}\varphi_{bca}[S_b,S_c]=0 .
\]
Pair with $[R_r,S_a]$ and sum. The linear term drops out.
The last term vanishes by infinitesimal conjugation invariance of
$\sum_{a,b,c}\varphi_{abc}\langle S_a,[S_b,S_c]\rangle$.
Positivity gives $[R_r,S_a]=0$. In a basis with
$[T_j,T_k]=T_i$ cyclically write the tangential part as
$\sum_i T_i\lambda_i$, $\lambda_i\in H$. The equations give
$\lambda_i=\lambda_j\times\lambda_k$. Unless all vanish, the
three vectors are pairwise orthogonal and their lengths satisfy
$l_i=l_jl_k$, so all are one. They constitute an oriented
orthonormal associative frame, and the entries span
$\mathfrak{su}(2)$, giving $R_r=0$. Conversely each such frame
solves the equations, and the adjoint group rotates the frame by
$SO(3)$. This is a pointwise statement about the boundary object.
\end{proof}

\subsection{The condition on a punctured bundle}\label{sec:model-criterion}
Let $R$ be a constant tuple satisfying \eqref{eq:residue-algebra}
with $R_r=0$ in the normal connection slot. Write $\mathcal H_R$
for the boundary object defined by the quadratic cocycle
\[
 1+\sum_M R_M C^M_{ij}/r_i\quad\bmod N^2
 \qquad\text{over }\mathcal A_{D,0}.
\]
It exists and is unique up to unique isomorphism over that
quadratic datum by Theorem~\ref{thm:pole-ring}. Equivalently it
is the restriction of the homogeneous model $W=R$.

\begin{corollary}\label{cor:pole-test}
A punctured Ward germ admits an evaluation frame in which the
inverse has the form $R/r+$ holomorphic terms if and only if it
admits an extension over $\mathcal A_D$ whose restriction to
$\mathcal A_{D,0}$ is isomorphic to $\mathcal H_R$.
Restriction from such extensions, without a chosen boundary
isomorphism, to the punctured domain is fully faithful.
For compact-real residues and positive data require a unitary frame
on the real slice and a compatible real boundary isomorphism. The criterion and full
faithfulness also hold with fixed unit determinant.
\end{corollary}
\begin{proof}
A frame with the prescribed pole defines holomorphic $W$ and hence
an extension by the theorem. Conversely an isomorphism on the
boundary gives a change of evaluation frame on $D$ conjugating the
residue to $R$. Extend the frame change constantly in $r$ to obtain
the prescribed form. In particular both normal connection matrices
$A_r,A'_r$ are holomorphic. A punctured isomorphism has body $g$
satisfying $\partial_r g=g A'_r-A_r g$ in the passive convention.
The regular linear equation extends $g$ and its inverse holomorphically
through zero, with holomorphic dependence on the other variables.
The remaining intertwining identities extend by continuity.
Theorem~\ref{thm:pole-ring} lifts this map uniquely, and its punctured
restriction agrees with the original by full faithfulness there.
The identities for reality and determinant extend in the same way.
\end{proof}

The condition concerns a meromorphic germ in some frame. General
smooth solutions with polyhomogeneous asymptotics need not be
covered by this criterion.

\section{Principal poles and the sharp normal order}\label{sec:principal}

Let $G$ be a connected complex simple linear algebraic group, with
Lie algebra $\mathfrak g$, compact form $G_c$ and Coxeter number
$h_G$. We work near $z^\prime_0\in D$ and retain the entire incidence fibre.

\subsection{Principal bundles and the model}\label{sec:generalG}
A Ward $G$-bundle has $G$-valued transitions and arrows, a normalized
boost action and holomorphically trivial principal restrictions to
the complete reduced fibres. In the real case the lift of compact
conjugation is required to admit fixed frames locally on the real
evaluation bundle. Such frames are not part of the data.

Theorem~\ref{thm:pole-ring} and Corollary~\ref{cor:pole-test} apply
with $G$ in place of $GL_n$. Indeed, in a faithful representation
$G\subset GL_d$, frame the vector evaluation bundle on a small
reduced base. On each complete fibre a holomorphic principal frame
differs from the vector frame by a constant matrix, by compactness.
Thus the reduction map to $GL_d/G$ is constant on each fibre.
Evaluation at any fixed point of $\mathcal P$ gives a holomorphic
map on the base. Since $GL_d\to GL_d/G$ is a holomorphic submersion,
a local lift gives a principal evaluation frame.
Across a square-zero step with kernel $J$, lifts of a fixed frame
exist locally by smoothness of $G$ and form a torsor for
$\mathfrak g\otimes J$ in that frame. They glue on Stein charts
by additive acyclicity and, for the evaluation jets, on the whole
product by $H^1(\mathcal P,\mathcal O)=0$. Circle averaging in the
torsor gives invariant lifts.

Use $\exp(P_{ij})$ for the quadratic transitions in the proof of
Theorem~\ref{thm:pole-ring}. Modulo $N^3$ the logarithm of the
triple defect has the same derivative and normal terms as before,
and the product term becomes $\tfrac12[P_{ij},P_{jk}]$ by the
Campbell--Hausdorff formula. This gives precisely
\eqref{eq:scaled-eqn} with coefficients in $\mathfrak g$. Higher
lifts and arrows use the same cohomology groups tensored with
$\mathfrak g$. Punctured arrows extend in $GL_d$ and remain in the
closed subgroup $G$. For compact data a fixed frame at one real point extends
to a local real analytic fixed frame. Indeed, the projection on
fixed loci is a submersion, by averaging tangent lifts with their
conjugates. Complexify this section locally and average successive
jet lifts in the affine torsors. These arguments apply also without a divisor.

Choose oriented orthonormal coordinates $(r,x^1,x^2,x^3)$ in
the physical summand and relabel the internal coordinates as
$(s,y^1,y^2,y^3)$ by the same rotation. This preserves $q$.
In eight dimensions one can first move any unit normal into the
physical summand by $\Spin(7,\C)_q$. Indeed, if $v\perp n$ annihilates
the tangent space $\mathfrak{spin}(7,\C)_q n$ to the orbit of a
unit normal $n$, then $n\wedge v$ annihilates every allowed curvature.
Proposition~\ref{prop:no-planes} gives $v=0$, so every orbit on the
connected unit quadric is open. The real argument is identical on
the unit sphere.

Fix a principal triple $T_i\in\operatorname{Lie}(G_c)$ with
$[T_j,T_k]=T_i$ for cyclic $(i,j,k)$. At a regular parameter choose
one of the three branches
\begin{equation}\label{eq:branch}
 w^3=\frac{u+iv}{u-iv},\qquad a=\frac{w+w^{-1}}2,\qquad
 b=\frac{w-w^{-1}}{2i}.
\end{equation}
Here $a,b$ are rotation coefficients with $a^2+b^2=1$. They
are real for $[u:v]\in\mathbb{RP}^1$ since $|w|=1$ in that case.
The eight-dimensional model and the reduced model are respectively
\begin{equation}\label{eq:model-pair}
 \begin{aligned}
 \mathcal A^0&=\frac1r\sum_{i=1}^3 T_i(a\,dx^i+b\,dy^i),\\
 (A^0,\phi^0)&=\frac1r\left(a\sum_iT_i\,dx^i,\ b\sum_iT_i\,dx^i\right).
 \end{aligned}
\end{equation}
The $dr$ and $ds$ components vanish. Denote the eight coefficients of
$r\mathcal A^0$ by $R$. We use the boundary type $\mathcal H_R$
of Corollary~\ref{cor:pole-test}. When $b=0$ we include this as a
Laurent model and do not assert ellipticity of the corresponding
real boundary problem. At $t=1$ the standard untilted pole in this
orientation has $(a,b)=(0,-1)$, whereas
$(\sqrt3/2,1/2)$ gives a different branch. See
\cite[\S2.4]{MazzeoWittenNahm} and
\cite[\S5.1]{Mikhaylov2018} for pole conventions.

Use coordinates $(r,X^i,s,Y^i)$ in the unrotated problem with
$s=y^r$ and $q_0=q_{1,0}$. The orthogonal change
\begin{equation}\label{eq:rotate-model}
 X^i=a x^i+b y^i,\qquad Y^i=-b x^i+a y^i
\end{equation}
fixes $r,s$. For a choice $e^{i\vartheta}=w$, its pullback spin
action is
\[
 \exp\!\left(\frac{\vartheta}{2}\sum_{i=1}^3
          \cl(dx^i)\cl(dy^i)\right).
\]
The three products act by $-i$ on $1$ and by $i$ on $\vol$.
The ratio of the $\vol$ and $1$ coefficients in the transform of
$q_0$ is $-w^3$, as required by \eqref{eq:Clifford-pencil}.
In eight dimensions this identifies the two spinor equations
and intertwines the odd quotients, including \eqref{eq:pole-ring}.
In these coordinates
the unrotated model has only the $T_i\,dX^i/r$ entries. Its
curvature on $(r,X)$ is anti-self-dual, so it solves the unrotated
equation. This proves \eqref{eq:residue-algebra} for $R$.
For reduction one imposes independence of $y,s$ \emph{after}
pullback. In the unrotated coordinates this means dependence on
$r$ and $aX-bY$ only.

Let $\mathsf W_D(R)$ denote the groupoid of Ward $G$-bundle germs
over $\mathcal A_D$ restricting to the isomorphism class of
$\mathcal H_R$ on $\mathcal A_{D,0}$, using real isomorphisms
in the compact case. No boundary identification is specified. Denote its analogue over
$\mathcal A_D/(N^3+\mathfrak d^{m+1})$ by
$\mathsf W_{D,m,\le4}(R)$. Its boundary type is the isomorphism
class of $\mathcal H_R\bmod N^3$. Thus the normal order $m$ refers to
$W=r\mathcal A$ and records the unscaled fields through order
$r^{m-1}$ along an open boundary patch.

\begin{theorem}\label{thm:coxeter}
In the unrotated temporal frame with fixed model, projection of the
unscaled remainder at order $r^k$ onto the $k$-eigenspace of the
indicial endomorphism $L$ in \eqref{eq:indicial-evolution} identifies
the isomorphism classes in $\mathsf W_D(R)$ with
\[
 \bigoplus_{k=1}^{h_G}\mathcal O_{D,z'_0}\otimes_\C\ker(kI-L).
\]
The automorphisms are the constant elements of $Z(G)$.
Restriction to $\mathsf W_{D,h_G+1,\le4}(R)$ is an equivalence,
and the normal order is optimal. These statements hold before and
after reduction and restrict to real analytic data with centre
$Z(G_c)$ in the compact case.
\end{theorem}

\subsection{The normal equations}
Choose a frame with residue $R$ as in Corollary~\ref{cor:pole-test}.
Then $W_r=O(r)$. In the passive convention temporal gauge requires
$r\partial_r g=-W_r g$ with $g|_D=1$. For analytic data this is
parallel transport for the regular coefficient $W_r/r$. For a normal
jet of order $m$, write $g=\sum_{j=0}^m r^j g_j$. We have
\[
 g_0=1,\qquad
 jg_j=-\sum_{\nu=1}^j(W_r)_\nu g_{j-\nu}\quad(1\le j\le m).
\]
This is the truncation of the $G$-valued transport for any holomorphic
$\mathfrak g$-valued lift of $W_r/r\bmod r^m$, hence is independent
of the lift. In unrotated coordinates write
\[
 \mathcal A_r=0,\qquad
 \mathcal A_{X^i}=T_i/r+U_i,\qquad
 \mathcal A_{Y^i}=V_i,\qquad \mathcal A_s=h,\qquad Z=(U,V,h).
\]
For $B\in\mathfrak g^3$ and $\xi\in\mathfrak g$ put
\[
 (MB)_i=[T_j,B_k]-[T_k,B_j],\qquad
 (P\xi)_i=[T_i,\xi],\qquad P^*B=\sum_i[B_i,T_i].
\]
Here and below $(i,j,k)$ is cyclic. With the invariant compact
inner product and its Hermitian extension, $P^*$ is adjoint to $P$
and $M$ is self-adjoint.

For the curvature calculation label the two four-tuples by
$(x_0,x_i)=(r,X^i)$ and $(y_0,y_i)=(s,Y^i)$.
Set
\[
 \mathsf X_{\alpha\beta}=F_{x_\alpha x_\beta}-F_{y_\alpha y_\beta},
 \qquad \mathsf Y_{\alpha\beta}=F_{x_\alpha y_\beta}-F_{x_\beta y_\alpha}.
\]
The Clifford calculation of \eqref{eq:Clifford-KW-identity}, now
applied to the full curvature, gives
$\mathsf X_{0i}=-\mathsf X_{jk}$,
$\mathsf Y_{0i}=\mathsf Y_{jk}$ and
$\sum_{\alpha=0}^3F_{x_\alpha y_\alpha}=0$ at $q_0$.
Substitution cancels the $r^{-2}$ terms and gives
\begin{equation}\label{eq:indicial-evolution}
 \begin{aligned}
 \partial_r Z&=r^{-1}LZ+\mathcal D Z+\mathcal Q(Z,Z),\\
 LZ&=(-MU,MV+Ph,P^*V).
 \end{aligned}
\end{equation}
Write $(\operatorname{curl}_X B)_i=\partial_{X^j}B_k-\partial_{X^k}B_j$
and similarly for $Y$. Polarization recovers the symmetric bilinear map $\mathcal Q$ from its diagonal values.

In the order $(U,V,h)$ the two regular terms are
\begin{equation}\label{eq:principal-D}
 \begin{aligned}
 \mathcal D Z&=
 \begin{pmatrix}
  -\operatorname{curl}_X U+\operatorname{curl}_Y V
        +\partial_s V-\nabla_Y h\\
  \nabla_X h-\partial_s U+\operatorname{curl}_X V+\operatorname{curl}_Y U\\
  -\operatorname{div}_X V+\operatorname{div}_Y U
 \end{pmatrix},\\[4pt]
 \mathcal Q(Z,Z)&=
 \begin{pmatrix}
  \bigl([h,V_i]-[U_j,U_k]+[V_j,V_k]\bigr)_i\\
  \bigl([U_i,h]+[U_j,V_k]+[V_j,U_k]\bigr)_i\\
  -\sum_i[U_i,V_i]
 \end{pmatrix}.
 \end{aligned}
\end{equation}
In the reduced problem substitute
$\partial_X=a\partial_x$, $\partial_Y=-b\partial_x$, $\partial_s=0$.
The fields in the reduced frame are
\begin{equation}\label{eq:reduced-Z}
 A_i=a(T_i/r+U_i)-bV_i,\quad
 \phi_i=b(T_i/r+U_i)+aV_i,\quad A_r=0,\quad \phi_r=h .
\end{equation}

\subsection{The resonant coefficients}
Write $V_\ell$ for the spin-$\ell$ module of dimension $2\ell+1$.
The principal decomposition \cite{Kostant1959} has the form
\[
 \mathfrak g=\bigoplus_{\ell\ge1}\mathfrak g_\ell,\qquad
 \mathfrak g_\ell=V_\ell\otimes M_\ell,\qquad
 \max\{\ell:M_\ell\ne0\}=h_G-1 .
\]
Indeed the semisimple element of the associated
$\mathfrak{sl}_2$-triple may be taken to be twice the sum of
the fundamental coweights. Its weights on root spaces are twice
the root heights, whose maximum before doubling is $h_G-1$.
Its centralizer in $G$ is a maximal torus. To commute also with
the raising element, which has a nonzero component in every simple
root space, a torus element must lie in the kernel of every simple
root. Thus the centralizer of the triple is $Z(G)$, which is
finite. In particular there is no spin zero.

Distinguish the internal spin $\ell$ from the total spin $j$
in $V_1\otimes\mathfrak g_\ell$. Write $E_{\ell,j}$ for the latter
isotypic component and $m_\ell=\dim M_\ell$.

\begin{lemma}\label{lem:positive-eigen}
On the internal spin $\ell$ summand, $L$ has the following positive
eigenvalues and eigenspaces.
\[
 \setlength{\arraycolsep}{6pt}
 \renewcommand{\arraystretch}{1.20}
 \begin{array}{@{}clc@{}}
 \textnormal{Eigenvalue} & (U,V,h) & \textnormal{Dimension}\\ \hline
 \ell & (B,0,0),\quad B\in E_{\ell,\ell+1} & (2\ell+3)m_\ell\\
 \ell+1 & (0,C+P\xi,\ell\xi),\quad
 C\in E_{\ell,\ell-1},\ \xi\in\mathfrak g_\ell & 4\ell m_\ell
 \end{array}
\]
The operator $L$ is self-adjoint and invertible. Its largest
eigenvalue over all internal spins is $h_G$.
\end{lemma}
\begin{proof}
Let $J_i$ act on a triple by cross product with the $i$th basis
vector. Then $M=\sum_i J_i\otimes\operatorname{ad}T_i$. All the
operators defining $L$ are tensored with the identity on $M_\ell$.
The negative sum of the squares of the diagonal generators is
$2+\ell(\ell+1)-2M$. Thus $M$ has eigenvalues $\ell+1,1,-\ell$
on total spins $\ell-1,\ell,\ell+1$. The equivariant map $P$
identifies $\mathfrak g_\ell$ with the middle summand, since
$P^*P=\ell(\ell+1)$. On $(P\xi,h)$ the last two components of
$L$ act as $(P(\xi+h),\ell(\ell+1)\xi)$, with eigenvalues
$\ell+1,-\ell$. Combining this with the other summands and $-M$
on $U$ proves the claim. The block form in \eqref{eq:indicial-evolution}
also shows that $L$ is self-adjoint.
\end{proof}

\begin{lemma}\label{lem:resonance}
A formal solution $Z=\sum_{k\ge0}r^k Z_k$ of
\eqref{eq:indicial-evolution} has $Z_0=0$. For every $k\ge1$
the recurrence
\begin{equation}\label{eq:normal-recurrence}
 (k-L)Z_k=\mathcal D Z_{k-1}
       +\sum_{p+q=k-1}\mathcal Q(Z_p,Z_q)
\end{equation}
is solvable for any earlier coefficients satisfying the preceding
equations. The projection of $Z_k$ onto $\ker(k-L)$ is free.
\end{lemma}
\begin{proof}
The constant equation after multiplication by $r$ is $LZ_0=0$.
Thus $Z_0=0$ by Lemma~\ref{lem:positive-eigen}. Inductively assume
that for $j<k$ the internal spins of $Z_j$ are at most $j$,
with spin $j$ confined to $(B,0,0)$ for $B\in E_{j,j+1}$ when $j>0$.
The operator $\mathcal D$ preserves internal spin. Equivariance of
the Lie bracket bounds its output spin by the sum of the input spins.
Thus the forcing has spin at most $k-1$. In spin $k$ only the free
$U$-component of Lemma~\ref{lem:positive-eigen} can occur, and all
higher spins vanish.

The only other possible resonance lies in the $(V,h)$ block at
$\ell=k-1$, when $\ell\ge1$ and $M_\ell\ne0$. A quadratic term
of spin $k-1$ must use the
top spins of both inputs, hence has only a $U$ component. The
linear forcing in the coupled block is consequently
\[
 F_B=\binom{\operatorname{curl}_Y B-\partial_s B}
               {\operatorname{div}_Y B},\qquad
 B\in E_{\ell,\ell+1},\quad MB=-\ell B,\quad P^*B=0 .
\]
Identify $(V,h)$ with the complex quaternion $H=h+\sum_i e_iV_i$
with coefficients in $\mathfrak g$, where
$e_ie_j=-\delta_{ij}+\sum_k\epsilon_{ijk}e_k$. Regard $B$ as
$\sum_i e_i B_i$. The coupled block $L_c$ and its forcing become
\begin{equation}\label{eq:resonant-cancel}
 L_c H=\sum_i e_i[T_i,H],\qquad
 F_B=-\partial_s B-\sum_i(\partial_{Y^i}B)e_i .
\end{equation}
Indeed the scalar and vector parts of $L_c H$ are $P^*V$ and
$MV+Ph$, and $-\sum_i(\partial_{Y^i}B)e_i$ has scalar part
$\operatorname{div}_Y B$ and vector part $\operatorname{curl}_Y B$.
Left and right multiplication commute and the $T_i$ are constant.
Thus $L_c B=-\ell B$ implies $L_c F_B=-\ell F_B$. The forcing
has zero projection onto the entire $(\ell+1)$-eigenspace.
This proves compatibility and completes the induction.
\end{proof}

\subsection{Convergence and normal jets}
\begin{proof}[Proof of Theorem~\ref{thm:coxeter}]
Choose arbitrary holomorphic sections of the positive eigenspaces
as free projections. At $1\le k\le h_G$ the two lemmas give the
remaining coefficients by inversion on the orthogonal complement.
For $k>h_G$ the inverse of $k-L$ has norm at most $1/(k-h_G)$.
To prove convergence, take a tangential polydisc of radius
$\rho>0$ centred at $z'_0$ with closure in the common domain.
Let $d(z')=\rho-\|z'-z'_0\|_\infty$ and
$u_k=\sup d(z')^k|Z_k(z')|$. For $k>h_G$ Cauchy's estimate with
radius $d(z')/k$ gives, using $(1-1/k)^{1-k}\le e$,
\[
 \sup d^k|\partial_j Z_{k-1}|\le e k\,u_{k-1}.
\]
Since $d\le\rho$ and $k/(k-h_G)\le h_G+1$, a constant $C$
independent of $\rho$ gives
\[
 u_k\le C u_{k-1}+C\rho\sum_{p+q=k-1}u_pu_q .
\]
By the implicit function theorem, the analytic solution near zero of
$H(t)=\sum_{k=1}^{h_G} u_k t^k+CtH(t)+C\rho tH(t)^2$, $H(0)=0$,
has nonnegative Taylor coefficients dominating $u_k$.
If $H$ has radius of convergence $t_0$, then on a smaller polydisc
with $d\ge d_*>0$ the series for $Z$ is normally convergent for
$|r|<d_*t_0$ by comparison with $H(|r|/d_*)$. Termwise
differentiation on smaller polydiscs proves the equation. The identical
argument applies in three tangential variables. Equivalently,
uniqueness preserves dependence on $aX-bY$ alone when imposed on
the seven-variable data.

The number of free components is
\[
 \sum_\ell (2\ell+3+4\ell)m_\ell
 =3\sum_\ell(2\ell+1)m_\ell=3\dim_{\C}\mathfrak g .
\]
For $m\ge1$ Theorem~\ref{thm:pole-ring} gives the scaled equations
and gauge law modulo $r^{m+1}$. Fix the residue and use the temporal
frame constructed above.

In this frame $W=R+rZ$ in the seven tangential slots of the
unrotated problem. Equation \eqref{eq:scaled-eqn} on those slots
is equivalent to
\[
 r\bigl((r\partial_r-L)Z-r\mathcal D Z-r\mathcal Q(Z,Z)\bigr)=0
      \pmod {r^{m+1}} .
\]
Comparing coefficients from $r$ through $r^m$ gives $LZ_0=0$
and \eqref{eq:normal-recurrence} for $1\le k\le m-1$. In particular
$m=1$ forces $Z_0=0$, while $m=0$ fixes only the residue.
At $m=h_G+1$ the jet contains every free projection, and hence
has a unique convergent extension in the normalized frame.

An arrow between normalized temporal frames satisfies
$r\partial_r g=0$, analytically or modulo $r^{m+1}$. It is therefore
independent of $r$. Comparison of residues puts it in the finite
group $Z(G)$, so it is locally constant and acts trivially.
Thus an arrow exists precisely when the normalized fields agree,
and then every central constant is an arrow. The recurrence gives
the same criterion at order $h_G+1$, proving full faithfulness.
Convergence gives essential surjectivity.

For sharpness take all free data zero except
\[
 Z_{h_G}=(0,P\xi,(h_G-1)\xi),\qquad
 0\ne\xi\in\mathfrak g_{h_G-1}
\]
with $\xi$ constant. All lower coefficients vanish. This solution
has the same scaled jet through order $h_G$ as the model but
$h=(h_G-1)r^{h_G}\xi+O(r^{h_G+1})$. The two solutions cannot be
related by a residual gauge transformation. After reduction
$\phi_r=h$ already distinguishes them. For real parameters the
operators, spectral projections and normalization preserve the
compact form. The highest isotypic component is defined over this
form by the real Casimir, so $\xi$ can also be chosen real.
\end{proof}

This proves Theorem~\ref{thm:principal-intro}. For $SL_n$,
Clebsch--Gordan on the endomorphisms of the irreducible principal
module, excluding scalars, gives one copy of each spin $1,\ldots,n-1$.
Thus $3(n^2-1)$ free functions occur through scaled order $n+1$.
For $SL_2$ the $r^2$ coefficient is a symmetric trace-free tensor
in $E_{1,2}$, and $r^3$ contributes a scalar and a triple.
For self-dual $0$-connections on asymptotically hyperbolic
four-manifolds, Usula \cite[Theorems~5.10, 5.12, 5.15 and \S5.4]{Usula}
finds a free symmetric trace-free tensor and a curvature obstruction
to the absence of logarithms.

\subsection{The free coefficients as normal extensions}
Put $\mathcal B=\mathcal A_{D,0}/N^3$ and
$\mathcal L=(\mathfrak d/\mathfrak d^2)\otimes_{\mathcal A_{D,0}}\mathcal B$.
Write $\mathcal H_R$ also for its restriction to $\mathcal B$.

\begin{proposition}\label{prop:normal-cohomology}
For $p\ge1$ fix a Ward object of type $R$ through normal order
$p-1$ and odd degree four. Its lifts to normal order $p$, with
the lower-order identification fixed, exist and have no nontrivial
automorphisms over that identification. Their isomorphism classes
form a torsor for
\[
 H^1\!\left(\mathcal B,
     \operatorname{ad}(\mathcal H_R)\otimes_{\mathcal B}
     \mathcal L^{\otimes p}\right)_0
 \simeq\mathcal O(D)\otimes_{\C}\ker\bigl((p-1)I-L\bigr).
\]
We use a small boundary polydisc $D$ in the chosen coordinates. The cohomology is on the ringed space with sheaf $\mathcal B$.
\end{proposition}
\begin{proof}
Existence follows from Lemma~\ref{lem:resonance} in temporal gauge,
starting with $Z_0=0$. The square-zero kernel of the truncation is
\[
 J_p=(\mathfrak d^p+N^3)/(\mathfrak d^{p+1}+N^3)
 \simeq\mathfrak d^p\otimes_{\mathcal A_D}\mathcal B
 \simeq\mathcal L^{\otimes p},
\]
since $\mathfrak d^p\cap N^3=\mathfrak d^pN^3$ by the chart
calculation preceding \eqref{eq:pole-graded}. As $\mathfrak dJ_p=0$,
ratios of lifted transitions are additive one-cocycles in
$\mathcal F=\ad(\mathcal H_R)\otimes_{\mathcal B}J_p$.
Conversely these cocycles act by multiplication, changes of lifted
frames give coboundaries, and relative automorphisms are global
sections of $\mathcal F$. Take boost invariants by circle averaging.
By Theorem~\ref{thm:pole-ring} and the centralizer calculation, two
boundary identifications differ by a constant central element, which
acts trivially on $\mathcal F$.

Put $\mathcal F_i=N^i\mathcal F/N^{i+1}\mathcal F$ for $0\le i\le2$.
In our coordinates these are copies of $\mathfrak g\otimes
\Lambda^{2i}K$ pulled back to $D\times\mathcal P$, using the chosen
normal coordinate and the reduced model frame.
By Proposition~\ref{prop:even-table}, $H^j(\mathcal F_i)=0$ for
$j\ne i$. Thus the filtration spectral sequence has only one row,
and invariant cohomology is computed by
\[
 H^0(\mathcal F_0)_0\xrightarrow{\partial^{(p)}_0}
 H^1(\mathcal F_1)_0\xrightarrow{\partial^{(p)}_1}
 H^2(\mathcal F_2)_0 .
\]
Here $H^1$ is the middle cohomology, with no extension ambiguity.
Write $c_{ij}=C_{ij}/r_i$. In the generators $r_i^p$ the transition
of $\mathcal F$ is $(1+c_{ij}^r)^p\operatorname{Ad}(H_{ij})$,
where $H_{ij}=1+R(c_{ij})\bmod N^2$ represents $\mathcal H_R$.
The base shifts $C_{ij}=r_ic_{ij}$ vanish on the boundary,
so the differentials are $\mathcal O(D)$-linear. They are
\[
 \partial^{(p)}_0\gamma=p\,dr\,\gamma+[R,\gamma],\qquad
 \partial^{(p)}_1 A=\mu_q\bigl((p-1)dr\wedge A+[R\wedge A]\bigr).
\]
Indeed the first formula uses the linear part of the transition
in $c_{ij}$. For the second, transport $A(C_{jk}/r_j)$ to chart
$i$. The denominator changes the power $p$ to $p-1$. The
degree-four defect is therefore
\[
 (p-1)c_{ij}^r A(C_{jk}/r_i)+[R(c_{ij}),A(C_{jk}/r_i)],
\]
whose cup class gives $\partial^{(p)}_1$. To check the composition,
use $[R\wedge(dr\,\gamma)]=-dr\wedge[R,\gamma]$. The terms with
coefficients $p-1$ and $-p$ combine, and Jacobi gives
\[
 \partial^{(p)}_1\partial^{(p)}_0\gamma
 =\mu_q\!\left(\left[\tfrac12[R\wedge R]-dr\wedge R,\gamma\right]\right)
 =0 .
\]
The last equality follows from \eqref{eq:residue-algebra} since
$\mu_q$ acts only on the two-form factor.

Since $R_r=0$, the normal slot
of $\partial^{(p)}_0\gamma$ is $p\gamma$. Hence $H^0(\mathcal F)_0=0$
and each degree-one class has a unique representative with $A_r=0$.
On that slice $\partial^{(p)}_1 A=0$ is $((p-1)I-L)A=0$ in the
unrotated frame by \eqref{eq:indicial-evolution}. This proves the
isomorphism. In particular the lift is unique up to unique relative
isomorphism for $p=1$ and for $p>h_G+1$.
\end{proof}

\subsection{Formal logarithmic expansions}
\begin{corollary}\label{cor:formal-logs}
Fix the principal model \eqref{eq:model-pair} in temporal gauge.
Before or after reduction, suppose the remainder formally solves
\eqref{eq:indicial-evolution} in the form
\[
 Z=\sum_{k\ge0} r^k P_k(\log r),
\]
where each $P_k$ is a polynomial whose coefficients are holomorphic
germs in the tangential variables. Then $P_0=0$, all $P_k$ are
independent of $\log r$,
and the resulting power series converges as a germ.
\end{corollary}
\begin{proof}
Treat $\tau=\log r$ as a formal variable with $r\partial_r\tau=1$.
After multiplication by $r$, the coefficient equation is
\[
 P'_k(\tau)+(kI-L)P_k(\tau)=F_k(\tau),
 \qquad F_0=0,
\]
where for $k\ge1$ the right side is that of
\eqref{eq:normal-recurrence} with $Z_j$ replaced by $P_j$.
Since $L$ is invertible, the highest power of $\tau$ forces $P_0=0$.
If the earlier polynomials are constant in $\tau$, their values
satisfy the ordinary recurrence. Thus $F_k$ is constant in $\tau$
and orthogonal to $\ker(kI-L)$ by Lemma~\ref{lem:resonance}.
Let $\pi_k$ denote orthogonal projection onto this kernel.
Since $L$ is self-adjoint, projection gives $(\pi_k P_k)'=0$. On its orthogonal complement $kI-L$
is invertible, so a positive highest power of $\tau$ is impossible.
This proves the induction. The finitely many free projections
have a common domain after shrinking. Theorem~\ref{thm:coxeter}
realizes them by a convergent germ whose Taylor coefficients agree
with $P_k$ by the recurrence.
\end{proof}

This formal argument assumes the indicated expansion. For
polyhomogeneity at the ordinary pole see
\cite[Proposition~5.9]{MazzeoWittenNahm}.

\subsection{Sharp uniqueness for smooth periodic solutions}\label{sec:smooth}

On a flat three-torus the largest indicial root gives a uniqueness
criterion without an expansion assumption. Work on the trivial $G_c$-bundle
with fixed real parameter, branch, principal residue and temporal
frame. Use $Z=(U,V,h)$ as in \eqref{eq:reduced-Z} and the real $L^2$
inner product on each slice.

\begin{proposition}\label{prop:smooth}
Let $Z,\widetilde Z$ be smooth periodic remainders solving the reduced
equation \eqref{eq:indicial-evolution} on $0<r<R_0$, uniformly bounded
in $L^\infty$ near zero. If
\[
 \|Z(r)-\widetilde Z(r)\|_2=o(r^{h_G})\quad(r\downarrow0),
\]
then $Z=\widetilde Z$ throughout the common interval.
The conclusion fails in general with $O(r^{h_G})$.
On any open interval in $r>0$, equality of the full fields in
temporal gauge on one slice implies equality throughout that
interval, with no hypothesis at the pole.
\end{proposition}
\begin{proof}
Put $v=Z-\widetilde Z$. By polarization,
\[
 v'=S(r)v+Ev,\qquad S(r)=\mathcal D+L/r,\qquad
 Ev=\mathcal Q(Z+\widetilde Z,v).
\]
On $(0,r_0]$, $r_0<R_0$, the multiplication operator $E$ has norm
bounded by a constant $C$. The operator $\mathcal D$ is symmetric
on smooth periodic fields by \eqref{eq:principal-D}, since curl is
symmetric and the adjoint of the gradient is minus the divergence.
Here the reality of $a,b$ matters.

Suppose $v(r_0)\ne0$. On the component of $\|v\|_2>0$ containing
$r_0$ use a Rayleigh quotient as in \cite{AgmonNirenberg}.
Set $q_v=(Sv,v)/\|v\|_2^2$ and $e=(S-q_v)v$. Differentiation and
Lemma~\ref{lem:positive-eigen} give
\[
 q_v'=\frac{-(Lv,v)/r^2+2\|e\|_2^2+2(e,Ev)}{\|v\|_2^2}
 \ge -\frac{h_G}{r^2}-\frac{C^2}{2}.
\]
Integrating back from $r_0$ yields $q_v(r)\le h_G/r+C_0$.
Since $(\log\|v\|_2)'\le q_v+C$, a second integration gives
$\|v(r)\|_2\ge c_0 r^{h_G}$ for some $c_0>0$. This excludes a
positive left endpoint of the component and contradicts the
hypothesis at zero. The sharpness example in the proof of
Theorem~\ref{thm:coxeter} has constant data and attains this order.

On a compact interior interval absorb $L/r$ into $E$. The same
argument with $S=\mathcal D$ and $S'=0$ excludes a zero to the
left of any nonzero slice. Reversing the radial variable replaces
$\mathcal D$ by $-\mathcal D$ and proves the other direction.
\end{proof}

With bounded remainders, agreement through scaled order $h_G+1$
with error $o_{L^2}(r^{h_G+1})$ thus implies uniqueness.
Existence for arbitrary smooth data remains outside this result.

\section{Nahm pole data and complex Chern--Simons flow}
\label{sec:flow}

Temporal gauge sets $A_r=0$. The additional condition $\phi_r=0$
restricts the free data and leads to Chern--Simons flow.

\subsection{Removing the normal Higgs field}\label{sec:remove-normal}
Use the notation of Section~\ref{sec:principal} after reduction.
For each internal spin $\ell$, denote the two free projections of
Lemma~\ref{lem:positive-eigen} by
\begin{equation}\label{eq:free-BC}
 (B_\ell,0,0)\quad\text{at } k=\ell,\qquad
 (0,C_\ell+P\xi_\ell,\ell\xi_\ell)\quad\text{at } k=\ell+1 ,
\end{equation}
where $B_\ell\in E_{\ell,\ell+1}$, $C_\ell\in E_{\ell,\ell-1}$
and $\xi_\ell\in\mathfrak g_\ell$, with holomorphic coefficients.
The symbol $B_\ell$ here denotes a triple, distinct from the spinor bracket.
Let $\operatorname{pr}_\ell$ denote projection to internal spin $\ell$.

\begin{proposition}\label{prop:normal-free}
For every regular parameter and every branch of \eqref{eq:branch},
the normal Higgs component vanishes identically if and only if
\begin{equation}\label{eq:normal-condition}
 \xi_\ell=\frac{b}{\ell(2\ell+1)}\operatorname{div}_x B_\ell
 \qquad\text{for every internal spin }\ell .
\end{equation}
All $B_\ell,C_\ell$ are then free. The optimal normal order in
the scaled fields remains $h_G+1$.
\end{proposition}
\begin{proof}
Write $h=\phi_r=\sum_{k\ge0}r^kh_k$. At $k=\ell+1$ the coupled
forcing of internal spin $\ell$ comes solely from $B_\ell$ by
Lemma~\ref{lem:resonance}. Formula~\eqref{eq:resonant-cancel}
and $\partial_Y=-b\partial_x$ give
\[
 F_{B_\ell}=-b\binom{\operatorname{curl}_x B_\ell}
                        {\operatorname{div}_x B_\ell},
 \qquad L_cF_{B_\ell}=-\ell F_{B_\ell}.
\]
The forced part is therefore $F_{B_\ell}/(2\ell+1)$. Adding the
free projection gives the exact formula
\begin{equation}\label{eq:normal-h}
 \operatorname{pr}_\ell h_{\ell+1}
    =\ell\xi_\ell-\frac{b}{2\ell+1}\operatorname{div}_x B_\ell .
\end{equation}
This proves necessity, including the derivative correction for
nonconstant boundary data.

For sufficiency, use the $s=y^r$ component of the eight-dimensional
Yang--Mills equation from Lemma~\ref{lem:Dirac-onshell}. In temporal
gauge this is
\begin{equation}\label{eq:normal-ym}
 \partial_r^2h+\sum_{i=1}^3\bigl(D_iD_i h+[\phi_i,[\phi_i,h]]\bigr)=0 .
\end{equation}
This is the operator in \eqref{eq:null-laplacian} applied to
$h$, since $[h,h]=0$. The $s$ direction here is an internal Euclidean
direction, whereas $\Psi$ in Proposition~\ref{prop:sextic} is a separate
null component. Multiplying by $r^2$ and using $a^2+b^2=1$ gives
\[
 (r^2\partial_r^2-\mathcal C_T)h+r\,\mathcal P_r h=0,\qquad
 \mathcal C_T=-\sum_i(\ad T_i)^2 ,
\]
where $\mathcal P_r$ is tangential with holomorphic coefficients
through $r=0$. If $h_k$ were the first nonzero coefficient, then
$\mathcal C_T h_k=k(k-1)h_k$. The spin-$\ell$ eigenvalue is
$\ell(\ell+1)$ and $\ell\ge1$. Thus $k=\ell+1$ and $h_k$ has
internal spin $\ell$. Equations~\eqref{eq:normal-condition}
and~\eqref{eq:normal-h} exclude this possibility.
Convergence follows from Theorem~\ref{thm:coxeter}.

The free count is
\[
 \sum_\ell\bigl((2\ell+3)+(2\ell-1)\bigr)m_\ell
      =2\dim_\C\mathfrak g .
\]
Vanishing of the internal coefficient $W_{y^r}=r\phi_r$ is
gauge invariant. Its vanishing through order $h_G+1$ tests
\eqref{eq:normal-h} for every $\ell$, so the unique extension of
that jet lies in the same sector. For the lower bound take only a
nonzero constant $C_{h_G-1}$, possible since $2(h_G-1)-1>0$.
Its contribution to $(rA_i,r\phi_i)$
at order $h_G+1$ is $(-b C_{h_G-1,i},a C_{h_G-1,i})$, with all
lower orders equal to the model. It cannot be removed by the
constant centre. The argument preserves compact real forms.
Thus the exponent in Proposition~\ref{prop:smooth} is sharp even
with $\phi_r=0$.
\end{proof}

For $SU(2)$ at $t=1$, $b=-1$, the five entries of the symmetric
trace-free $B_1$ and the scalar in $C_1$ are free, while
$\xi_1=-\operatorname{div}_xB_1/3$. Varying the boundary frame
adds three gauge directions, distinct from the three Higgs modes.

\subsection{A conserved quantity from the second coefficient}
\label{sec:phase}
Fix a real parameter and branch on the trivial $G_c$-bundle over
a flat three-torus $Y$ with parallel oriented orthonormal coframe
$dx^i$. Periodic real analytic data give solutions on a common
collar by uniqueness and compactness. For finite-dimensional real
analytic families this holds locally in the parameters by including
their complexifications in the majorant argument.

Let $z=A_Y+i\phi_Y$ and $\sigma=A_r+i\phi_r$. Conjugation on the
complexified Lie algebra fixes the compact real form. Put
\[
 \lambda=-\frac{u+iv}{u-iv}=-w^3,\qquad |\lambda|=1 .
\]
In the orientation $dr\wedge\operatorname{vol}_Y$,
the radial part of the two curvature projections in \eqref{eq:KW} is
\begin{equation}\label{eq:cs-flow}
 \partial_r z=d_z\sigma+\lambda *_Y\overline{F_z}.
\end{equation}
Indeed the radial curvature of $A+i\phi$ is
$\partial_r z-d_z\sigma$. When $\sigma=0$ the remaining equation is
$\mu=d_{A_Y}^*\phi_Y=0$. This is the moment condition for the
Chern--Simons flow \cite[Propositions~6.1--6.2]{GU}.

Normalize an invariant inner product by
$\langle T_i,T_j\rangle=\delta_{ij}$, extend it complex bilinearly
and use the fixed temporal frame with prescribed residue. Set
\begin{equation}\label{eq:cs-def}
 \begin{aligned}
 \operatorname{CS}(z)&=\int_Y
 \left(\tfrac12\langle z\wedge dz\rangle+
       \tfrac16\langle z\wedge[z\wedge z]\rangle\right),\\
 H(z)&=\operatorname{Im}\bigl(\bar\lambda\operatorname{CS}(z)\bigr).
 \end{aligned}
\end{equation}
Write $T=\sum_i T_i\,dx^i$ and define
$c=\tfrac13\sum_i\langle T_i,C_{1,i}\rangle$.

For the hyperbolic $\mathfrak{so}(3)$ problem, Mikhaylov
\cite[(A.15), (A.21)]{Mikhaylov2018} relates the conserved value
relative to the model to the singlet in the second coefficient.
For the ordinary pole, He \cite[\S3.3, Corollary~3.10]{HeExpansion}
relates an integrated second coefficient to end data. Here we
evaluate the rotated functional in the fixed flat frame for every
simple group and real branch, allowing a nonzero normal Higgs field.

\begin{proposition}\label{prop:cs-phase}
For the full compact KW equations, including nonzero $\phi_r$,
\begin{equation}\label{eq:cs-phase}
 \frac{d}{dr}\bigl(\bar\lambda\operatorname{CS}(z)\bigr)
    =\|F_z\|_{L^2(Y)}^2,\qquad
 H(z(r))=-3\int_Y c\,\operatorname{vol}_Y .
\end{equation}
The second identity uses the model framing. The conserved quantity
can be prescribed arbitrarily even with $\phi_r=0$.
\end{proposition}
\begin{proof}
The variation of $\operatorname{CS}$ in direction $\alpha$ is
$\int_Y\langle\alpha\wedge F_z\rangle$. The $d_z\sigma$ contribution
integrates to zero by Bianchi and closedness of $Y$. Equation~\eqref{eq:cs-flow}
then gives the derivative in \eqref{eq:cs-phase} with the Hermitian
norm on complexified forms.

Write $z=z_0+\delta z$, where $z_0=wT/r$ and
$\delta z=w(U+iV)=O(r)$ by \eqref{eq:reduced-Z}. Since
$\bar\lambda w^3=-1$, the model contributes only to the real
part of $\bar\lambda\operatorname{CS}$. The integrated linear term is
\[
 \bar\lambda\int_Y\langle\delta z\wedge F_{z_0}\rangle
   =-\frac{1}{r^2}\int_Y\sum_i\langle T_i,U_i+iV_i\rangle
                                      \operatorname{vol}_Y .
\]
All higher terms are $O(r)$ since $d_{z_0}\delta z=O(1)$.
Write $V^{[j]}=[r^j]V$. Then $V^{[1]}=0$, and $(0,T,0)$ lies in $\ker(2I-L)$ since $MT=2T$
and $P^*T=0$. Hence the pairing with $V^{[2]}$ sees only $C_1$
in \eqref{eq:free-BC}. Taking the imaginary part and passing to the
limit proves the formula. The choice $C_1=cT$ is free in both
sectors. Residual constant central transformations do not change
the framing formula.
\end{proof}

\begin{corollary}\label{cor:flat-end}
Choose a faithful representation of $G$ of dimension $N$ and a
$G_c$-invariant Hermitian metric. Write $\langle X,Y\rangle=-\kappa\operatorname{tr}(XY)$ in that
representation, with $\kappa>0$. If a solution as above continues
on $Y\times(0,\infty)$ and a sequence of slices with $r\to\infty$
converges in $C^1$ modulo complex gauge to a flat complex connection,
then
\begin{equation}\label{eq:period-test}
 -3\int_Y c\,\operatorname{vol}_Y
     \ \in\ 4\pi^2\kappa\,\operatorname{Im}(\bar\lambda)\,\mathbb Z .
\end{equation}
In particular, at $t=0,\infty$ the mean of $c$ must vanish.
\end{corollary}
\begin{proof}
The representation has trivial determinant by connectedness and
semisimplicity, and the trace normalization exists by simplicity.
We may compute the periods in $SL_N(\C)$. A gauge transformation
shifts $\operatorname{CS}$ by an element of $4\pi^2\kappa\mathbb Z$.
Indeed, join the two connections by a smooth path constant near the
ends and glue by the transformation. Transgression identifies the
difference, up to orientation, with
$-\tfrac{\kappa}{2}\int_{Y\times S^1}\operatorname{tr}(F\wedge F)$.
The second Chern number is integral and $\operatorname{tr}F=0$.

Every flat $SL_N(\C)$ connection on $Y$ has zero Chern--Simons
invariant modulo these periods. The commuting holonomies have a
common invariant full flag, yielding a parallel flag of subbundles.
Each successive quotient is a flat complex line, hence smoothly
trivial since $H^2(Y,\mathbb Z)$ is torsion free. Smooth splittings
give a global adapted frame, which we normalize to determinant one.
The connection matrix is upper triangular with closed diagonal
entries. Both traces in \eqref{eq:cs-def} then vanish pointwise.

The functional is continuous in $C^1$ and the subgroup in
\eqref{eq:period-test} is closed, also when it is zero. Taking the
limit along the gauged sequence proves the claim by
Proposition~\ref{prop:cs-phase}.
\end{proof}

For constant $c$, the test concerns $-3c\operatorname{vol}(Y)$.
It applies even when $\phi_r=0$. The representation periods may
strictly contain the gauge periods of $G$.

\subsection{Finite-radius singularities and flat ends}\label{sec:singlet}
The flat analogue of the symmetric ansatz of
\cite[eq.~(4.7)]{Mikhaylov2018} illustrates both the use and the
limitation of the period test.

\begin{proposition}\label{prop:singlet}
Let $C_1=cT$ for a real constant $c$, and set all other free data
to zero. For $c=0$ the model approaches the flat zero connection.
For $c\ne0$ the curvature of $z$ blows up at the finite radius
\begin{equation}\label{eq:singlet-radius}
 r_c=\frac13\int_{-\infty}^{\infty}
          \frac{ds}{(s^2+9c^2)^{2/3}}
     =r_1 |c|^{-1/3}.
\end{equation}
If $\operatorname{Im}(\bar\lambda)\ne0$, some singular solutions
satisfy \eqref{eq:period-test} for all faithful representations.
\end{proposition}
\begin{proof}
The ansatz $z=w\chi(r)T$, $\sigma=0$ satisfies the moment condition
and reduces \eqref{eq:cs-flow} to
\[
 \chi'=-\overline\chi^{\,2},\qquad
 \chi=r^{-1}+icr^2+O(r^3).
\]
Indeed $*_Y F_z=w^2\chi^2T$. The recursion preserves this form because
brackets of the $T_i$ close in the principal subalgebra, and the
triples proportional to $T$ are eigenvectors of $M$ with $P^*T=0$.
Thus the indicated free data give this solution by convergence and
uniqueness. The model corresponds to $\chi=1/r$.

Since $(\chi^3)'=-3|\chi|^4$, the imaginary part of $\chi^3$ is
$3c$ by the expansion. For $c\ne0$ its real part $y$ satisfies
\[
 y'=-3(y^2+9c^2)^{2/3},\qquad y(0^+)=+\infty .
\]
Bounded $y$ keeps $\chi$ bounded, so the ordinary differential
equation continues until $y$ reaches $-\infty$. Separation of
variables gives \eqref{eq:singlet-radius}. Even under complex gauge,
the invariant $\langle F_{z,12},F_{z,12}\rangle=w^4\chi^4$
diverges in modulus there. If $\operatorname{Im}(\bar\lambda)\ne0$,
choose $-3c\operatorname{vol}(Y)=8\pi^2\operatorname{Im}(\bar\lambda)$.
Indeed $2/\kappa=-2\operatorname{tr}(T_3^2)$ is integral. Each
irreducible summand of highest weight $m$ for the principal
$\mathfrak{sl}_2$ contributes
$\tfrac12\sum_{j=0}^m(m-2j)^2=\binom{m+2}{3}$, since
$2iT_3$ is a Cartan generator of the triple.
\end{proof}

Parallel transport from an overlap slice puts any smooth continuation
in temporal gauge. Proposition~\ref{prop:smooth} forces agreement
up to the singularity, where the invariant precludes continuation.

The compact curvature can even vanish in the limit. Take $t=1$,
$w=e^{i\pi/6}$ and $c>0$.
Write $\chi=\rho e^{i\theta}$ with $\theta\to0$ at the pole.
As $r\uparrow r_c$, the path $\chi^3=y+3ic$ gives
$\pi/3-\theta=O(\rho^{-3})$. Hence $\alpha=\operatorname{Re}(w\chi)$
is $O(\rho^{-2})$ and
$\alpha'=-\rho^2\cos(\pi/6-2\theta)=O(\rho^{-1})$.
Since $A_i=\alpha T_i$ and $A_r=0$, even the four-dimensional
compact curvature $F_A$ tends to zero.

\paragraph{Opposite data at zero conserved value.}
He and Mazzeo \cite[\S2.1.3, Proposition~5.2]{HeMazzeoClass}
reduce the ordinary $SU(n)$ problem on a flat product torus with
a steady end and $\phi_r=0$ to Nahm's equations. The limiting
commuting triple matters \cite[\S3]{AtiyahBielawski}.
We compare two classical axial solutions
\cite[(5.12), (5.15)]{HoughtonIrwinMountain} in our conventions.

\begin{proposition}\label{prop:paired}
For every real parameter and branch, let $d>0$ and set all free
data to zero except
\[
 B_1=\pm\tfrac{d^2}{6}(T_1,T_2,-2T_3).
\]
Both germs have $\phi_r=0$ and $c=0$. For the plus sign the curvature
of $z$ blows up at $r=\pi/d$. For the minus sign the solution exists
for all $r>0$ and $z$ tends to the flat connection $wdT_3\,dx^3$.
\end{proposition}
\begin{proof}
Set $z_i=w f_i T_i$ with $f_i$ real, without summation, and
$\sigma=0$. The moment condition holds term by term.
Since $\lambda\bar w^2=-w$, equation~\eqref{eq:cs-flow} becomes
$f_i'=-f_jf_k$ for cyclic indices. The two solutions below are
verified by direct differentiation.
\[
 \setlength{\arraycolsep}{7pt}
 \renewcommand{\arraystretch}{1.16}
 \begin{array}{@{}ccc@{}}
 \textnormal{Sign} & f_1=f_2 & f_3\\ \hline
 + & d\csc(dr) & d\cot(dr)\\
 - & d/\sinh(dr) & d\coth(dr)
 \end{array}
\]
Their expansions at the pole are
\[
 (f_1,f_2,f_3)=\frac{(1,1,1)}r
       \pm\frac{d^2r}{6}(1,1,-2)+O(r^3).
\]
The correction at order $r$ is symmetric and trace free. The fields
stay in the principal subalgebra and $V=h=0$, so these are exactly
the stated free projections. In the first family
$|\langle F_{z,12},F_{z,12}\rangle|=d^4\csc^4(dr)$. In the second,
$f_1,f_2\to0$ and $f_3\to d$ exponentially.
\end{proof}

At $t=1$, $w=-i$, the second family has $A=0$ and limiting Higgs
field $-dT_3\,dx^3$, whose norm distinguishes it from the model
under compact gauge. In \cite[(22)]{HeMazzeoClass} the corresponding
triple is $-\phi_i=f_iT_i$. Thus the uniqueness statement in
\cite[Theorem~1.1(ii), Proposition~5.3]{HeMazzeoClass} requires
care with the end data. Allowing the commuting limit to vary
precludes uniqueness even at $c=0$.

\subsection{Symplectic geometry of the slice data}\label{sec:trace}
We now set $\phi_r=A_r=0$. Regard complex connections on $Y$ as a
real affine space with the constant two-form
\[
 \Omega(\alpha,\beta)=
 \operatorname{Im}\int_Y\langle\bar\alpha\wedge *_Y\beta\rangle .
\]
Fix the real parameter, the branch, the residue and a common slice
$r_*>0$. Write $\mathrm{ev}_{r_*}$ for evaluation on that slice.
At $z_0=wT/r$, let $\mathcal T_{r_*}$ be the real span of the
linearized traces obtained by varying $B_\ell,C_\ell$ at zero
free data in the normalized analytic construction, together with
$d_{z_0(r_*)}\gamma$ for real analytic compact gauge parameters
$\gamma$. We include only germs extending smoothly to $r_*$
as solutions of the linearized flow and moment equation.
Families are defined on a common collar containing the slice.

\begin{proposition}\label{prop:lagrangian}
For normalized solutions with $\phi_r=0$, the slice value modulo
compact gauge determines the germ. On every finite-dimensional
real analytic family of these solutions, $\mathrm{ev}_{r_*}^*\Omega=0$.
The identity persists on adding compact gauge directions.
At the homogeneous model the $L^2$ closure of $\mathcal T_{r_*}$ is
Lagrangian for $\Omega$. On each real Fourier block the normalized
linearized data are Lagrangian after linear symplectic reduction by
the compact gauge directions.
\end{proposition}
\begin{proof}
If two slice values agree up to compact gauge, extend that gauge
constantly in $r$. All temporal fields then agree at $r_*$ because
$\phi_r=0$. Interior uniqueness in Proposition~\ref{prop:smooth}
applies on each compact subinterval, before any comparison of
residues. Comparing the leading triples now forces the gauge to
be central and hence constant.

A variation $\alpha$ of \eqref{eq:cs-flow} in the stated gauge satisfies
$\partial_r\alpha=\lambda *_Y\overline{d_z\alpha}$.
For two variations the derivative of the complex integral defining
$\Omega$ is
\[
 \bar\lambda\int_Y\langle d_z\alpha\wedge\beta\rangle+
 \lambda\int_Y\langle\bar\alpha\wedge\overline{d_z\beta}\rangle .
\]
The summands are conjugate by integration by parts, so $\Omega$ is
conserved. Each variation is $O(r)$ at fixed residue. The limit of the
pairing is zero. For a compact gauge parameter $\gamma$,
\[
 \Omega(d_z\gamma,\alpha)
   =\int_Y\langle\gamma,(d\mu)_z\alpha\rangle\,\operatorname{vol}_Y ,
\]
as follows by writing $\alpha=\delta A_Y+i\delta\phi_Y$ and
integrating by parts. The right side vanishes for tangent vectors to
$\mu=0$, including gauge directions by equivariance.

At the model, take the constant Fourier block or the real sine and
cosine block of a nonzero frequency pair. Let $n$ be its real scalar
dimension, respectively one or two, and $d=\dim_\R G_c$. The
linearized equations have constant tangential coefficients.
The $2dn$ choices of linearized $B_\ell,C_\ell$ in this block produce
solutions by differentiating the analytic construction. They stay in
the block by the recurrence and extend to any $r_*>0$ by the linear
ordinary differential equation away from zero.

In fact, each finite set of blocks comes from analytic families
reaching the prescribed slice. The free data are entire on the
universal cover. In the proof of Theorem~\ref{thm:coxeter} choose
$Ct_0<1/2$, then $\rho t_0>2r_*$. For this fixed $\rho$ the first
$h_G$ coefficients tend uniformly to zero with the complex
amplitudes, for all polydiscs centred on the real torus, by
periodicity and the finite recursion. Thus $P=\sum_{k\le h_G}u_kt^k$
is uniformly small on $|t|\le t_0$. The map
$H\mapsto P+CtH+C\rho tH^2$ is a contraction of a sufficiently
small closed ball in the supremum norm once the amplitudes are
small enough. Taking $d(z^{\prime})\ge\rho/2$ gives normal convergence past
$r_*$. The allowed amplitudes may depend on the frequencies.

Add the $dn$ compact gauge parameters in the same block. If the sum
vanishes at $r_*$, uniqueness of the linear equation implies that the
normalized variation equals $-d_{z_0(r)}\gamma$ throughout the collar,
using the same $r$-independent $\gamma$. Its $O(r)$ behaviour forces
$[T_i,\gamma]=0$ for all $i$. The principal triple has zero Lie
centralizer, so $\gamma=0$ and the free projections vanish as well.
Thus the isotropic sum has dimension $3dn$ in a symplectic space of
dimension $6dn$. It is Lagrangian. If $K$ is the gauge subspace, then
$K^\Omega=\ker d\mu$ in the block, so the normalized image in
$K^\Omega/K$ is Lagrangian of dimension $2dn$.

The real Fourier blocks are mutually symplectically orthogonal and
preserved by multiplication by $i$. Finite sums of the block
Lagrangians belong to $\mathcal T_{r_*}$. Their Hilbert direct sum equals
its own symplectic orthogonal, as can be checked in each block.
Since $|\Omega(\alpha,\beta)|\le\|\alpha\|_2\|\beta\|_2$, the
closure of $\mathcal T_{r_*}$ remains isotropic. It must therefore equal
this direct sum. No bounded evolution operator on $L^2$ is used.
\end{proof}

The nonlinear flow mixes frequencies but preserves constant fields.

\begin{corollary}\label{cor:constant-lag}
For each fixed $r_*>0$, the spatially constant data with $\phi_r=0$
near the homogeneous model give a local Lagrangian submanifold in
the finite-dimensional symplectic quotient of constant slice fields
at $\mu=0$ by constant compact conjugation.
\end{corollary}
\begin{proof}
The constant equations close under the bracket. The stabilizer of
the model triple is the centre, so the effective compact action is
free near its orbit by the slice theorem. The moment map is a
submersion there by the pairing identity above. The quotient thus
has dimension $4d$. The analytic map from the $2d$ constant data
has injective differential at the model by the constant block of
Proposition~\ref{prop:lagrangian}. After shrinking it is an embedding
and its image is isotropic of half dimension.
\end{proof}

Proposition~\ref{prop:normal-free}, Proposition~\ref{prop:cs-phase},
Corollary~\ref{cor:flat-end} and Proposition~\ref{prop:lagrangian}
prove Theorem~\ref{thm:flow-intro}.

\section{Finite transitions and nonabelian inverses}\label{sec:scope}

\subsection{A formula for the full transition matrices}\label{sec:finite-formula}
Return to the four-dimensional coordinates of
Section~\ref{sec:charts}. We construct full transitions by
solving linear systems independent of the rank and spacetime
variables. Use $d=\delta_0+\delta_1$ from \eqref{eq:finite-odd-d}
and the homogeneous coordinate ring $R$ of $\mathcal P$.

For $m=2,4,\ldots,14$ choose a linear right inverse $\mathsf T_m$ on the
image of
\[
 \delta_0:R_1\otimes\Lambda^{m+1}U_q\longrightarrow
 R_2\otimes\Lambda^m U_q,\qquad U_q=\operatorname{Ann}_{S^*}(q).
\]
Choose these maps separately in each boost weight, over the real
form when available. They act entrywise on matrix coefficients.

\begin{proposition}\label{prop:finite-formula}
Let $M$ run over the eight weight-zero directions of $E_8^*$.
Suppose that the graded quadratic class $\sum_M U_M c^M$ has zero
quartic obstruction. Define
\begin{equation}\label{eq:finite-L-recursion}
 \begin{aligned}
 L_1&=\sum_M b^M U_M(\widetilde x),\\
 D_m&=\delta_1 L_{m-1}
       +\sum_{\substack{a+b=m\\a,b\ \textnormal{odd},\ a,b>0}}L_aL_b,\\
 L_{m+1}&=-\mathsf T_m D_m\qquad (m=2,4,\ldots,14).
 \end{aligned}
\end{equation}
The recursion is well defined. Put $L=\sum_{j=0}^7L_{2j+1}$.
On the cover of \eqref{eq:quotient-even-coordinates} define
\begin{equation}\label{eq:finite-transition}
 H_i=I-\eps_i L,\qquad
 G_{ij}=H_i^{-1}H_j=I+(\eps_i-\eps_j)L+\eps_i\eps_j L^2.
\end{equation}
The $H_i$ are auxiliary matrices on the $Q_q$ quotient. The $G_{ij}$
descend to graded Ward transitions with the prescribed class. In a
quotient chart they use at most six derivatives of the $U_M$. At real parameters
the condition $U_M(\bar x)^\dagger=-U_M(x)$ gives positive compact
reality. Traceless coefficients give determinant one.
\end{proposition}
\begin{proof}
Each $L_a$ has degrees $(1,a)$ in $(\zeta,\omega)$. Starting with
$\delta_0L_1=0$, suppose $D=dL_{<m}+L_{<m}^2$ has no terms below
degree $m$ in $\omega$, where $L_{<m}=\sum_{a<m}L_a$.
Its degree-$m$ term is $D_m$. The identity $dD+[L_{<m},D]=0$
implies $\delta_0D_m=0$. By \eqref{eq:even-tor} the obstruction
to solving $\delta_0L_{m+1}=-D_m$ belongs to
\[
 \operatorname{Tor}^P_m(R,P/(U_q))_{m+2}
 \simeq H^2(\mathcal P,\Lambda^{m+2}K).
\]
For $m=2$ the cycle is
$D_2=\frac12\sum_{M,N}\mathcal F_{MN}b^M b^N$, representing precisely
the quartic obstruction by \eqref{eq:universal-b} and the cup product
calculation. For $m=4$ the invariant part of the obstruction group
vanishes, and for $m\ge6$ the entire group vanishes by
Proposition~\ref{prop:even-table}. Each $b^M$ has weight zero and
the recursion preserves this weight. After the last correction $dL+L^2$ has even exterior degree at
least sixteen in fifteen generators, so it vanishes.

We have $d\eps_i=1$, $(\eps_i L)^2=0$ and
$(d+L)H_i=\eps_i(dL+L^2)=0$. Thus the products $H_i^{-1}H_j$
are basic, homogeneous of degree zero in $\zeta$, and satisfy
the cocycle identity. Their reduction is the identity and they are
boost invariant. Their degree-two term is
$\sum_M U_M(\eps_i-\eps_j)b^M$ by \eqref{eq:alpha-quadratic-primitive}.
This identifies the quadratic class. On the $i$-slice,
$s=\eps_i=0$, $\widetilde x=\widehat x_i$, and $G_{ij}=I-\eps_j L$.
The term $L_{15}$ completes the flatness equation before taking
the slice. Only $L_1,\ldots,L_{13}$ contribute in the fourteen odd
variables on the slice. By induction $L_{2a+1}$ uses at most $a$ derivatives.

The sum of products in \eqref{eq:finite-L-recursion} is half the
sum of the graded commutators. Its matrix coefficients are therefore
ordinary Lie brackets. For real parameters use a real boost
eigenbasis and real right inverses. Then $\mathsf T_m$ and differentiation preserve
skew-Hermitian reality, so $H_i=\exp(-\eps_i L)$ satisfies
$(\tau^*\overline{H_i})^t=H_i^{-1}$ with multiplicative conjugation
of odd coefficients. The same holds for $G_{ij}$, with evaluation
metric $I$. The bracket argument also preserves tracelessness.
\end{proof}

For coefficients with a simple pole, \eqref{eq:finite-L-recursion}
gives $L_{2a+1}=O(r_i^{-a-1})$ on the $i$-slice. A derivative raises
the pole order by at most one, and products add the bounds.
Thus $-\eps_j L_{2a+1}$ has odd degree $2a+2$ and belongs to
$\mathcal A_D$. The same holds for the inverse transitions.

\subsection{A Heisenberg inverse at every regular parameter}
Let $N_1=E_{12}$, $N_2=E_{23}$ and $N=E_{13}$ in
$\mathfrak{sl}_3$. In a fixed reduced frame prescribe the quadratic
transitions $I+N_1 C_{ij}^{y^1}+N_2 C_{ij}^{y^2}+N\Gamma_{ij}$
modulo odd degree four, with
\begin{equation}\label{eq:heis-quadratic-input}
 \Gamma_{ij}=\lambda\widehat x_i^1C_{ij}^{x^2}
       +\sigma\widehat x_i^1C_{ij}^{y^2}
       +\eta\widehat x_i^3C_{ij}^{y^4}.
\end{equation}
We determine which triples $(\lambda,\sigma,\eta)\in\C^3$ lift.

\begin{proposition}\label{prop:heis-ward-cocycle}
Put $p=2uv/(u^2+v^2)$ and $\rho=(v^2-u^2)/(u^2+v^2)$.
The liftable triples form the affine line
\[
 (\lambda,\sigma,\eta)=(1+kp,k\rho,-k),\qquad k\in\C .
\]
There are representatives terminating in odd degree four. Their
inverse images are pairwise gauge inequivalent and satisfy
$F_{A+i\phi}\ne0$ for $k\ne0$.
\end{proposition}
\begin{proof}
The only nonzero product of the three matrix units is $N_1N_2=N$.
The central defect on triple overlaps, with the factor $N$ omitted, is
\[
 C^{y^1}\smile C^{y^2}+\lambda C^{x^1}\smile C^{x^2}
   +\sigma C^{x^1}\smile C^{y^2}+\eta C^{x^3}\smile C^{y^4}.
\]
The first term comes from matrix multiplication and the other three
from $\widehat x_j^\mu-\widehat x_i^\mu=C^{x^\mu}_{ij}$ in
\eqref{eq:heis-quadratic-input}. By Proposition~\ref{thm:quartic-conormal}
the class vanishes precisely when
\[
 f=dy^1\wedge dy^2+\lambda\,dx^1\wedge dx^2
      +\sigma\,dx^1\wedge dy^2+\eta\,dx^3\wedge dy^4
\]
annihilates $q$ by Clifford multiplication. The two nontrivial
components of this test, in orientation $1234$, are
\[
 u(\lambda-1)+v(\sigma+\eta)=0,\qquad
 v(\lambda-1)-u(\sigma-\eta)=0.
\]
Solving for $\lambda-1,\sigma$ with $k=-\eta$ gives the stated line.
Since $\cl(dy^1)\cl(dy^2)$ is invertible, the internal product
has nonzero class. Cancellation requires coordinate shifts
from a central quadratic term.

For a point on this line let $\Delta$ denote the displayed defect
with each $C^M$ replaced by $b^M$ and each cup by multiplication.
The quartic calculation gives a primitive $s_\Delta=\mathsf T_2\Delta$
with $d s_\Delta=\delta_0s_\Delta=\Delta$ since it is independent of
spacetime. Replace $\Gamma_{ij}$ in the central entry by
$\Gamma_{ij}+\kappa_{ij}$, where
\[
 \kappa_{ij}=(\eps_j-\eps_i)s_\Delta+\eps_i\eps_j\Delta .
\]
This cochain has degree zero in $\zeta$. It descends since
$d\eps_i=1$ and the two terms in $d\kappa_{ij}$ cancel.
Moreover
\[
 \begin{aligned}
 (\check\delta\kappa)_{ijk}
   &=(\eps_i-\eps_j)(\eps_j-\eps_k)\Delta,\\
 C^M_{ij}C^L_{jk}
   &=-(\eps_i-\eps_j)(\eps_j-\eps_k)b^Mb^L.
 \end{aligned}
\]
Thus the correction cancels the entire defect. No higher terms occur
since $N$ annihilates all three matrix units on both sides.
Reading off the quadratic class gives
\begin{equation}\label{eq:heis-inverse}
 A=\lambda N x^1\,dx^2,\qquad
 \phi=N_1\,dx^1+N_2\,dx^2+N(\sigma x^1\,dx^2+\eta x^3\,dx^4).
\end{equation}
Indeed $F_A=\lambda N\,dx^{12}$, $B_\phi=N\,dx^{12}$,
$d_A^*\phi=0$ and $d_A\phi=N(\sigma\,dx^{12}+\eta\,dx^{34})$.
Consequently
\[
 F_{A+i\phi}=kN\bigl((p+i\rho)\,dx^{12}-i\,dx^{34}\bigr).
\]
The relation $(d_A\phi)_{34}=-k(B_\phi)_{12}$ recovers $k$ under
simultaneous conjugation, even when $p=0$. For real parameters a compact-real structure
would make the Higgs components skew-adjoint for a nondegenerate
Hermitian form at each real point. This is impossible since
$\phi_1\phi_2=N\ne0$ whereas
$(\phi_1\phi_2)^\dagger=\phi_2\phi_1=0$, with the adjoint taken
in that form.
\end{proof}

For $t=k=1$, \eqref{eq:heis-inverse} has $F_A=2Ndx^{12}$,
$[\phi_1,\phi_2]=N$ and $F_{A+i\phi}=N(dx^{12}-i\,dx^{34})$.

\subsection{Positive pole data without continuous Euclidean symmetries}
\begin{corollary}\label{cor:asymmetric}
For each real branch of the four-dimensional principal $SU(n)$ model,
$n\ge2$, there are positive Ward extensions whose inverse images on
a sufficiently small real collar $0<r<\epsilon$ are locally
irreducible, have $B_\phi\ne0$ and $F_{A+i\phi}\ne0$,
and admit no nonzero infinitesimal Euclidean symmetry up to gauge.
\end{corollary}
\begin{proof}
Use the notation of Section~\ref{sec:principal}. Set all free projections to zero
except the spin-one datum
\[
 Z_2=(0,fT,0),\qquad T=(T_1,T_2,T_3),\qquad
 f(x)=1+(x^1)^2+2(x^2)^2+3(x^3)^2 .
\]
Here $MT=2T$ and $P^*T=0$, and $Z_0=Z_1=0$.
Theorem~\ref{thm:coxeter} gives a positive extension.
Proposition~\ref{prop:normal-free} gives $\phi_r=0$ identically.
The recursion
stays in the principal Lie algebra and gives
\[
 \begin{aligned}
 A_i&=aT_i/r-br^2 fT_i+O(r^3),\\
 \phi_i&=bT_i/r+ar^2 fT_i+O(r^3),\qquad \phi_r=0.
 \end{aligned}
\]
The leading terms of $F_{ri}$ are $-aT_i/r^2$ if $a\ne0$ and
$-2br fT_i$ otherwise. Thus these curvatures span the principal
Lie algebra for small $r>0$, which acts irreducibly on $\C^n$.
The leading terms of $\phi_i$ do not commute, including when $b=0$,
and $(F_{A+i\phi})_{ri}=-(a+ib)T_i/r^2+O(r)$.

Normalize the inner product by $\langle T_i,T_j\rangle=\delta_{ij}$.
A Euclidean Killing field is affine, and the solution is real
analytic for $r>0$. Thus an infinitesimal symmetry on an open
subset forces the corresponding Lie derivatives of invariant
tensors to vanish throughout the connected interior patch.
In particular the field preserves
$|\phi|^2=3b^2/r^2+O(r)$ if $b\ne0$. For $b=0$ use the positive
leading multiple of $r^{-4}$ in $|F_A|^2$. The most singular term
in the Lie derivative forces the normal component to vanish on $r=0$.
Since the field is affine with skew linear part, it is tangential
and independent of $r$. It preserves $\partial_r$ and the tangential
metric, hence also the contraction
\[
 \lim_{r\downarrow0}\left(\sum_i\langle F_{ri},\phi_i\rangle
                          +\frac{3ab}{r^3}\right)
    =-3(a^2+2b^2)f(x).
\]
A tangential Killing field preserving $f$ has zero translation part
and skew linear part commuting with $\operatorname{diag}(1,2,3)$.
Both parts vanish.
\end{proof}

\section{Discussion}\label{sec:discussion}

The highest principal spin fixes the last independent normal
coefficient, while the spin-one singlet alone can exclude a flat
end. Both are visible in the scaled quadratic class subject to the
quartic equation. The scalar operator \eqref{eq:null-laplacian}
also occurs twice, as the sextic obstruction for the null field
$\Psi$ and as the equation controlling $\phi_r$.

A global Chern--Simons integration cycle would require control at
large fields. Even locally, maximality of the isotropic trace space
at nonconstant backgrounds remains open. Curved boundaries introduce
additional curvature terms at resonance \cite{HeExpansion,Usula}.

\appendix

\section{Spinor identities and the Yang--Mills equation}
\label{app:spin-conventions}
On $\mathcal D_8=\Lambda^\bullet(\mathbb C^4)^*$ put
$\Pi_8=(-1)^{\deg}$ and $H_8(s,t)=[\tau(s)\wedge t]_{e^{1234}}$,
with $\tau|_{\Lambda^k}=(-1)^{k(k-1)/2}$. Set
\[
 \sigma_1=\begin{pmatrix}0&1\\1&0\end{pmatrix},\qquad
 \sigma_3=\begin{pmatrix}1&0\\0&-1\end{pmatrix},\qquad
 J=\begin{pmatrix}0&1\\-1&0\end{pmatrix}.
\]
For $j=1,\dots,4$ use the Clifford operators of
Section~\ref{sec:CliffordPW} and define
\[
 \begin{aligned}
 \Gamma^{x^j}&=i\cl(dx^j)\otimes\sigma_3, &\qquad
 \Gamma^{y^j}&=i\cl(dy^j)\otimes\sigma_3,\\
 \Gamma^9&=I\otimes\sigma_1, &
 \Gamma^0&=I\otimes J.
 \end{aligned}
\]
The metric is $\eta=\operatorname{diag}(1,\ldots,1,-1)$,
$S=\ker(\Pi_8\otimes\sigma_3-I)$, and $\mathcal C=H_8\otimes J$.
With $m$ ranging over all ten directions and $(s_a)$ a basis of $S$,
the symmetric bilinear matrices are
\begin{equation}\label{eq:explicit-gamma-convention}
 \gamma^m_{ab}=\mathcal C(s_a,\Gamma^ms_b)=2B^m_{ab}.
\end{equation}

Write $a=v+iu$, $b=v-iu$. The spinor
$q=(a\,1+b\,\mathrm{vol})\otimes(1,0)^t$ pairs with itself under
$H_8$ in its Fock factor to give $2ab$.
Since $J\sigma_1=\sigma_3$ and $J^2=-I$, its bracket has components
$B^9(q,q)=ab$, $B^0(q,q)=-ab$, with the other eight zero. This gives
\eqref{eq:q-square}. The boost in \eqref{eq:boost-grading} is the
complexification of the connected spin boost of the real Lorentzian
plane $\R^{1,1}$. Write $R$ for the matrix of $H_8$ in the ordered monomial
basis. It has $R^2=I$, and
$\mathfrak c=(R\otimes I_2)\circ\text{coefficientwise conjugation}$
commutes with all $\Gamma^m$ and with $\Pi_8\otimes\sigma_3$. Its
restriction to $S$ gives the Majorana--Weyl real structure. For
$R_S=(R\otimes I_2)|_S$ the matrices satisfy
$R_S^t\gamma^mR_S=\overline{\gamma^m}$, which makes $B$ real. This
conjugation exchanges $1$ and $\mathrm{vol}$ in $S_8^+$ and fixes
$q_{u,v}$ for real $u,v$.

For the Fierz identity in Lemma~\ref{lem:syzygies}, write
$\zeta=(p,m)$ in
$S_8^+\oplus S_8^-$, $P_0=H_8(p,p)$ and $M_0=H_8(m,m)$.
For an orthonormal coframe of $E_8$ put $c_j=\cl(e^j)$.
Exterior multiplication and contraction are self-adjoint for $H_8$,
as follows by reversing exterior products in its definition.
Hence $H_8(c_i p,c_j p)=-\delta_{ij}P_0$ by the Clifford relation.
For $P_0\ne0$ the eight vectors $c_jp$ form a basis of $S_8^-$,
so expansion in this basis gives
\[
 \sum_j H_8(m,c_jp)^2=-P_0 M_0 .
\]
The identity holds for all $p$ by polynomiality. The components of
$B(\zeta,\zeta)$ in the eight Euclidean directions and the last two
directions are, respectively,
\[
 -iH_8(m,c_jp),\qquad \tfrac12(P_0-M_0),\qquad
 -\tfrac12(P_0+M_0).
\]
Their Lorentzian square vanishes. Differentiating along $s\in S$
gives the linear syzygy
\[
 \eta\bigl(B(\zeta,\zeta),B(\zeta,s)\bigr)=0.
\]

\subsection*{The superspace constraint and the body equation}
For Proposition~\ref{prop:sextic} we prove the needed implication
of the superspace constraint theorem of Harnad--Shnider \cite{HS}
in our normalization. The argument
uses only the linear syzygies and graded Jacobi identities.

\begin{lemma}\label{lem:body-YM}
On a free module of rank $n|0$ over superspace with ordinary
complex coefficients, let $\nabla_a=D_a+\mathcal A_a$ and
$\nabla_m=\partial_m+\mathcal A_m$, where
$D_a=\partial_{\theta^a}+\frac12\gamma^m_{ab}\theta^b\partial_m$
and any unused $\partial_m$ are zero. If
$\{\nabla_a,\nabla_b\}=\gamma^m_{ab}\nabla_m$ with $\gamma^m=2B^m$,
then the curvature $F_{mn}=[\nabla_m,\nabla_n]$ satisfies
$(\nabla^m F_{mn})|_{\theta=0}=0$.
\end{lemma}
\begin{proof}
The indices $m,n,p,r$ run over the ten vector directions.
All brackets are graded. On endomorphism-valued coefficients,
$\nabla$ is the induced adjoint derivative. Set $F_{am}=[\nabla_a,\nabla_m]$.
The three-odd Jacobi identity is $\gamma^m_{(ab}F_{c)m}=0$.
By Lemma~\ref{lem:syzygies}, applied coefficientwise, this means
$F_{am}=(\gamma_m)_{ab}\chi^b$ for an odd spinor $\chi$.
Write $X^b{}_a=\nabla_a\chi^b$. The Jacobi identity with two odd indices gives the first relation in
\begin{equation}\label{eq:gamma-X}
 X^t\gamma_m+\gamma_m X=\gamma^n F_{nm},\qquad
 X=-\tfrac14\widetilde\gamma^p\gamma^r F_{pr}.
\end{equation}
Indeed the symmetric dual blocks
$\widetilde\gamma^p=(\Gamma^p\mathcal C^{-1})|_{S^*\to S}$
obey $\gamma^m\widetilde\gamma^n+\gamma^n\widetilde\gamma^m
=2\eta^{mn}I$ and the reversed relation. Substitution verifies that the second formula solves the first,
with transposition only in spinor indices.
In an orthonormal basis a homogeneous solution commutes with
every $\gamma_m^{-1}\gamma_n$, hence with the even Clifford
algebra. Irreducibility makes it scalar in spinor indices and
the homogeneous equation then makes it zero.

By antisymmetry of $F_{pr}$ we have $\operatorname{tr}_S X=0$. Contracting the anticommutator
on $\chi$ gives $T_a:=\gamma^m_{ab}\nabla_m\chi^b=\nabla_bX^b{}_a$.
Using the one-odd Jacobi identity and the Clifford contraction
\[
 \begin{aligned}
 \nabla_b F_{pr}
  &=(\gamma_r)_{bd}\nabla_p\chi^d-(\gamma_p)_{bd}\nabla_r\chi^d,\\
 (\gamma^r\widetilde\gamma^p-\gamma^p\widetilde\gamma^r)\gamma_r
  &=(2-10-10)\gamma^p=-18\gamma^p ,
 \end{aligned}
\]
we obtain from \eqref{eq:gamma-X}
\[
 T=-\tfrac14(\gamma^r\widetilde\gamma^p-\gamma^p\widetilde\gamma^r)
              \gamma_r\nabla_p\chi=\tfrac92 T .
\]
Thus $T=0$. Apply $\nabla_c$ and take the body. The commutator term
$[F_{cm},\chi]$ has zero body since $\chi|_{\theta=0}=0$.
Substituting \eqref{eq:gamma-X} again gives
\[
 0=\left.\gamma^m\widetilde\gamma^p\gamma^r\nabla_mF_{pr}
       \right|_{\theta=0}
  =2\gamma^r\left.(\nabla^p F_{pr})\right|_{\theta=0}.
\]
The totally alternating Clifford term vanishes by the even Bianchi
identity. The ten $\gamma^r$ are linearly independent, which proves
the claim.
\end{proof}

\section*{AI use declaration}
The author used ChatGPT (OpenAI) to assist with the derivation
and verification of the quartic cup product, the sextic obstruction
and resonance cancellation, as well as manuscript preparation.
The author takes full responsibility for the final manuscript.

\raggedbottom

\end{document}